\documentclass[a4paper,12pt]{article}
\usepackage[british]{babel}
\usepackage{amsmath}
\usepackage{amssymb}
\usepackage{amsthm}
\usepackage{mathtools}

\usepackage{cite}

\usepackage{booktabs}

\usepackage{esint}

\usepackage{mathrsfs}
\usepackage{bbm}

\usepackage{color}

\makeatletter
\let\my@saved@original@eqref\eqref 
\renewcommand*{\eqref}[1]{
  \begingroup
    \let\normalfont\relax
    \my@saved@original@eqref{#1}
  \endgroup
}
\makeatother
\makeatletter
\renewcommand*\env@matrix[1][r]{\hskip -\arraycolsep
  \let\@ifnextchar\new@ifnextchar
  \array{*\c@MaxMatrixCols #1}}
\makeatother

\newcommand{\ord}[1]{\mathcal{O}\left(#1\right)}

\newcommand{\e}{\mathrm{e}}

\newcommand{\eps}{\varepsilon}
\newcommand{\norm}[2]{\|{#1}\|_{#2}}

\newcommand{\bignorm}[2]{\left\| {#1} \right\|  _{#2}}

\newcommand{\Z}{\mathbb{Z}}

\newcommand{\R}{\mathbb{R}}
\newcommand{\C}{\mathbb{C}}
\newcommand{\K}{\mathbb{K}}

\newcommand{\A}{\mathcal{A}}
\newcommand{\B}{\mathcal{B}}

\newcommand{\PS}{\mathcal{P}}

\newcommand{\rarrow}{\quad\Rightarrow\quad}

\newcommand{\qmbox}[1]{\quad\mbox{#1}\quad}

\newcounter{tmp}
\newcommand{\makeballnumber}[1]{\setcounter{tmp}{\theenumi}%
\setcounter{enumi}{#1}%
\leavevmode \csname beamer@@tmpl@enumerate item\endcsname%
\setcounter{enumi}{\thetmp}}
\newcommand{\makeball}{\leavevmode \csname beamer@@tmpl@itemize item\endcsname}

\renewcommand{\Re}{\mathrm{Re}}

\renewcommand{\i}{\mathbf{i}}

\definecolor{seb}{rgb}{0.9,0,0}

\newcommand{\dt}{\,\mathrm{d}t}

\newcommand{\dx}{\,\mathrm{d}x}
\newcommand{\dy}{\,\mathrm{d}y}

\usepackage{microtype}
\usepackage{placeins,multirow}
\usepackage{pgfplots}
\pgfplotsset{compat=1.9}
\usepackage[hidelinks]{hyperref}
\hypersetup{
  pdftitle={Reaction-diffusion problems with multiple shifts},
  pdfauthor={Sebastian Franz},
  pdfkeywords={singular perturbation, spatial shifts, layer-adapted meshes, finite elements}
}

\title{Reaction--diffusion problems with multiple shifts}
\author{Sebastian Franz\thanks{Institute of Scientific Computing,
  Technische Universit\"at Dresden, Germany.\\
  \texttt{sebastian.franz@tu-dresden.de}}}
\date{\today}

\renewcommand{\K}{\mathcal{K}}
\renewcommand{\PS}{\mathbbm{P}}

\theoremstyle{plain}
\newtheorem{theorem}{Theorem}[section]
\newtheorem{lemma}[theorem]{Lemma}
\newtheorem{remark}[theorem]{Remark}

\begin{document}
  \maketitle
  \begin{abstract}
    We consider a singularly perturbed reaction--diffusion problem with
    finitely many spatial shifts in the reaction term. By mapping equal
    subintervals to a common reference interval, we obtain a local system
    with transmission conditions. Under a spectral condition on the
    reaction matrix and an invertibility condition on the limiting
    matching matrix, we derive an exact decomposition into a regular
    part and two layer parts for sufficiently small perturbation parameters.
    Under coercivity the decomposition holds for $0<\eps\leq1$.
    On equidistributed Bakhvalov meshes the conforming Galerkin method
    of degree $p$ converges uniformly in the balanced norm with order
    $N^{-p}$ and in the energy norm with error of order
    $N^{-(p+1)}+\sqrt\eps N^{-p}$. We also analyse S-type and Dur\'an-type
    meshes. Two numerical examples illustrate the estimates.
  \end{abstract}



\section{Introduction}

  Let $h>0$ and let $m\geq 2$ be an integer. We set $\Omega=(0,mh)\subset\R$.
  We fix a finite non-empty set $\K\subset\Z\setminus\{0\}$ and consider
  the reaction--diffusion problem with multiple shifts on $\Omega$,
  \begin{subequations}\label{eq:scalar}
    \begin{equation}
       -\eps_{\mathrm{phys}}^2 u''(s)+a_0(s)u(s)+\sum_{k\in\K}a_k(s)u(s+kh)=f(s),
    \end{equation}
    where $a_k\colon\Omega\to\R$ for $k\in\K\cup\{0\}$. The perturbation parameter is $0<\eps_{\mathrm{phys}}\ll1$
    and $f$ is the right-hand side. For a given function $\eta$ we prescribe
    the exterior values
    \begin{equation}
      u(s)=\eta(s),\qquad s\notin\Omega,
    \end{equation}
  \end{subequations}
  and require the interior traces to satisfy $u(0)=\eta(0)$ and $u(mh)=\eta(mh)$.
  The shifts require exterior values only on a subset of
  $[h\min(0,\min\K),0]\;\cup\;[mh,mh+h\max(0,\max\K)]$.

  We keep $h$, $m$ and $\K$ fixed as the perturbation parameter tends to zero.
  We rewrite the scalar problem~\eqref{eq:scalar} as a system. We subdivide
  $\Omega$ into cells $I_i=((i-1)h,ih)$ and consider the problem on each cell.
  At every interior cell boundary, we require the transmission conditions
  \[
    \lim_{s\uparrow ih}u(s)=\lim_{s\downarrow ih}u(s),\qquad
    \lim_{s\uparrow ih}u'(s)=\lim_{s\downarrow ih}u'(s),\qquad 1\le i<m.
  \]
  We map each cell to $(0,1)$ by setting, for $x\in(0,1)$,
  \[
    s_i(x):=(i-1+x)h,\qquad v_i(x):=u(s_i(x)),\qquad
    \eps:=\eps_{\mathrm{phys}}/h,
  \]
  and collect all pieces of $u$ into a vector
  \[
    V:=(v_1,\ldots,v_m)^\top.
  \]
  On a cell $I_i$ the shifted value $u(s_i(x)+kh)$ is exactly $v_j(x)$
  for $j:=i+k\in\{1,\ldots,m\}$, while otherwise it is given by $\eta$.
  Thus \eqref{eq:scalar} becomes
  \begin{equation}\label{eq:ode}
    L_\eps V:=-\eps^2 V''+C(x)V=G(x),\qquad 0<x<1,
  \end{equation}
  where, with $a_k:=0$ for $k\not\in \K\cup\{0\}$, $C:=(c_{ij})$ and $G:=(G_i)$ are given by
  \begin{align*}
    c_{ij}(x)&:=a_{j-i}(s_i(x)),\qquad i,j\in\{1,\dots,m\},\\
    G_i(x)&:=f(s_i(x))-\sum_{\substack{k\in\mathcal K\\i+k\notin\{1,\ldots,m\}}}
                              a_k(s_i(x))\eta(s_i(x)+kh),\qquad i\in\{1,\dots,m\}.
  \end{align*}
  With $g_L=\eta(0)$ and $g_R=\eta(mh)$ the folded conditions read
  \begin{equation}\label{eq:trans}
   v_1(0)=g_L,\quad v_m(1)=g_R,\qquad
   v_i(1)=v_{i+1}(0),\quad v_i'(1)=v_{i+1}'(0),\quad 1\leq i<m.
  \end{equation}
  We parametrise the interface values by endpoint data.
  For $t\in\R^{m-1}$, we define the endpoint insertion maps
  \[
    P_Lt=(0,t_1,\ldots,t_{m-1})^\top,\qquad
    P_Rt=(t_1,\ldots,t_{m-1},0)^\top.
  \]
  With $e_i$ denoting the $i$th coordinate vector in $\R^m$, we write the
  value conditions in \eqref{eq:trans} as
  \begin{equation}\label{eq:bc}
    V(0)=g_Le_1+P_Lt,\qquad V(1)=g_Re_m+P_Rt,
    \qquad t\in\R^{m-1}.
  \end{equation}
  The derivative matching condition is
  $P_R^\top V'(1)-P_L^\top V'(0)=0$ and determines the unknown
  interface values together with the differential equation.

  We call \eqref{eq:ode}, \eqref{eq:trans} the folded transmission problem.
  The differential equation holds on each open cell, and the traces of
  $u$ and $u'$ agree at the interfaces since $v_i'=hu'\circ s_i$.
  Conversely, joining the components of a folded solution gives a solution
  of the scalar problem with these transmission conditions.

  When a result assumes $C,G\in C^r([0,1])$, a sufficient
  condition is that each restriction of $a_k$ and $f$ to a cell extends to
  $C^r$ on its closure, and that each exterior-data restriction used in the
  definition of $G$ extends to $C^r$ on the corresponding shifted cell.
  These extensions provide the required one-sided endpoint derivatives.

  In the analysis below we impose homogeneous endpoint values.
  For general data we use the affine lift
  \[
    \ell(s)=g_L+(g_R-g_L)s/(mh),\qquad
    L=(\ell\circ s_1,\ldots,\ell\circ s_m)^\top.
  \]
  The lifted solution $\widetilde V=V-L$ satisfies \eqref{eq:bc} with
  $g_L=g_R=0$. Since $L''=0$, the lifted right-hand side is
  $\widetilde G=G-CL$. We subsequently write $V,G$ for the lifted
  quantities. The physical lift belongs to every finite element space
  of degree at least one with the prescribed endpoint values.

  Differential equations with shifted arguments arise in models in which the
  response at one state depends on values at other states. Examples include
  models of neuronal variability, where excitatory and inhibitory inputs can
  produce jumps in a neuron's membrane potential. We refer to the discussions in
  \cite[Sec.~1]{BFLR23} and \cite[Sec.~1]{ElangoUnyong23}.

  Singularly perturbed problems with one fixed shift have been studied using
  transmission formulations and layer-adapted methods. For analytic data,
  \cite{NX13} establishes robust $hp$ finite element convergence for a
  stationary reaction--diffusion problem. In \cite{BFLR23}, a time-dependent
  extension is considered and a modified spatial bilinear form is used for
  the balanced-norm analysis. Discontinuous and weak Galerkin methods for
  single-shift problems are considered in \cite{ZarinDelay14,TopraksevenDelay24},
  and related convection--diffusion problems in \cite{BFLRconv23}. Problems
  with both delay and advance are studied in \cite{ElangoUnyong23}.

  More generally, layer-adapted meshes and balanced-norm analysis for
  singularly perturbed reaction--diffusion problems are discussed in
  \cite{RST08,LinssMeshes10,RoosSchopf15,RoosBalancedSystems18,ZLBalanced21}.
  Balanced estimates for Dirichlet systems, including systems with distinct
  perturbation parameters, are studied in \cite{ALPBalanced25}. Such results
  do not automatically provide stability for transmission conditions.
  Here we consider finitely many shifts that are integer multiples of a common
  cell length. We fold the scalar problem into a coupled transmission system
  and analyse its matching matrix and solution decomposition. Under coercivity
  and the stated mesh hypotheses, we establish energy and balanced-norm
  convergence for the standard conforming Galerkin method. The spectral
  decomposition also applies under more general hypotheses.

  We use the Euclidean vector norm and its induced matrix norm.
  Unless otherwise specified, function norms refer to the reference
  interval $(0,1)$. We write $A\lesssim B$ if $A\leq cB$ with a constant
  independent of $\eps$, the mesh and the right-hand side. It may depend
  on $m,h$, the fixed polynomial degree, the coefficient bounds and the
  fixed grading parameters. We specify further dependencies where needed.

  In Section~\ref{sec:decomp} we establish solvability and derive the
  solution decomposition. In Section~\ref{sec:analysis} we construct
  layer-adapted meshes and prove the Galerkin error estimates in the
  energy and balanced norms. Section~\ref{sec:numerics} presents two
  numerical examples.

\section{Solution decomposition}\label{sec:decomp}
  We start with the case of a constant coefficient matrix $C\in\R^{m\times m}$,
  where we impose the condition
  \begin{equation}\label{eq:spec}
    \sigma(C)\cap(-\infty,0]=\varnothing.
  \end{equation}
  Thus $C$ has no real non-positive eigenvalue.
  For variable $C$ we consider two hypotheses,
  the pointwise spectral condition
  \begin{equation}\label{eq:specpoint}
   \sigma(C(x))\cap(-\infty,0]=\varnothing,
   \qquad 0\leq x\leq 1,
  \end{equation}
  and the stronger coercivity condition
  \begin{gather}\label{eq:coercive}
    C_s(x):=\tfrac{1}{2}(C(x)+C(x)^\top)\geq\gamma I,\qquad\gamma>0.
  \end{gather}
  The latter implies the spectral condition.

  \subsection{Constant coefficient matrices}
  Under \eqref{eq:spec}, the principal square root $S=C^{1/2}$
  is unique and has its spectrum in the open right half-plane. See \cite[Sec.~3.1.6]{HighamLin15}.
  As a consequence, $S$ is real.
  We set $\mu=\min\Re\,\sigma(S)>0$ and fix $0<\kappa<\mu$. For each fixed nonnegative integer $j$,
  we have
  \begin{equation}\label{eq:decay}
    \norm{S^j\e^{-tS}}{}\lesssim \e^{-\kappa t},\qquad t\ge0,
  \end{equation}
  because each Jordan block contributes an exponential times a polynomial
  and the strict inequality $\kappa<\mu$ absorbs the latter.

  We start with the regular part of the decomposition.
  \begin{lemma}\label{lem:kernel}
    Let $r\geq 1$ be an integer. For any right-hand side $G\in C^r([0,1];\R^m)$
    there is a particular solution
    $R_\eps$ of $L_\eps R_\eps=G$ satisfying
    \[
     \norm{R_\eps}{C^r}\lesssim\norm{G}{C^r},\qquad
     \norm{R_\eps}\infty+\eps\norm{R_\eps'}\infty\lesssim\norm{G}\infty.
    \]
  \end{lemma}
  \begin{proof}
    We denote the Green's function of the constant-coefficient operator
    $
      -\varepsilon^2\frac{d^2}{dx^2}+C
    $
    on the whole line $\R$ by $K_\eps$. It is given by
    \[
      K_\eps(t)=\frac{1}{2\eps}S^{-1}\e^{-|t|S/\eps},
      \qquad t\in\R.
    \]
    We choose an extension $\widetilde G\in C^r(\R;\R^m)$, with compact support,
    such that $\widetilde G=G$ on $[0,1]$ and
    \[
     \norm{\widetilde G}{L^\infty(\R)} \leq C_r\norm{G}{L^\infty(0,1)},\qquad
     \norm{\widetilde G}{C^r(\R)}      \leq C_r\norm{G}{C^r([0,1])},
    \]
    where $C_r$ only depends on $r$. Such an extension can be constructed using
    finite linear combinations of reflected values near the endpoints,
    followed by a smooth cutoff.
    Then we set
    \begin{equation}\label{eq:kernel}
      R_\eps(x)
        =(K_\varepsilon*\widetilde G)(x)
        =\int_{\R}\frac{1}{2\eps}S^{-1}\e^{-|x-t|S/\eps}\widetilde G(t)\dt.
    \end{equation}
    The kernel $K_\eps$ and $\eps K_\eps'$ have uniformly bounded $L^1$ norms by \eqref{eq:decay}.
    Thus, the convolution proves the supremum bounds.
    The regularity estimate follows by $j\leq r$ times integration by parts.
  \end{proof}
  Next, we define the homogeneous solutions
  \begin{align}\label{eq:profiles}
    H_L(x)&=\sinh((1-x)S/\eps)\sinh(S/\eps)^{-1},&
    H_R(x)&=H_L(1-x).
  \end{align}
  The inverse exists because the zeros of $\sinh$ are imaginary and $\Re\,\sigma(S)>0$.
  They satisfy $L_\eps H_L=L_\eps H_R=0$,
  $H_L(0)=H_R(1)=I$, and $H_L(1)=H_R(0)=0$.

  Therefore, every homogeneous solution can be written as $H_La+H_Rb$ with endpoint
  values $a,b\in\R^m$. With $T=\e^{-S/\eps}$ we obtain
  \[
    H_L(x)=\left(\e^{-xS/\eps}-\e^{-(2-x)S/\eps}\right)(I-T^2)^{-1}
  \]
  and for small $\eps$, and each fixed $j$, it follows
  \begin{equation}\label{eq:profilebounds}
    \norm{H_L^{(j)}(x)}{}\lesssim\eps^{-j}\e^{-\kappa x/\eps},\qquad
    \norm{H_R^{(j)}(x)}{}\lesssim\eps^{-j}\e^{-\kappa(1-x)/\eps}.
  \end{equation}
  We define the two matrices
  \[
    D_\eps^{\rm tr}=S\coth(S/\eps),\qquad
    K_\eps^{\rm tr}=S\sinh(S/\eps)^{-1}.
  \]
  For the layer component $E=H_La+H_Rb$, we have
  \[
   \eps E'(0)=-D_\eps^{\rm tr}a+K_\eps^{\rm tr}b,\qquad
   \eps E'(1)=-K_\eps^{\rm tr}a+D_\eps^{\rm tr}b.
  \]
  With $R_\eps$ and $E$ we have the components of the solution decomposition,
  but there is the scaled derivative mismatch
  \[
   \mathcal J_\eps(a,b)
     = P_R^\top(D_\eps^{\rm tr}b-K_\eps^{\rm tr}a)
      +P_L^\top(D_\eps^{\rm tr}a-K_\eps^{\rm tr}b).
  \]
  Thus we have to find suitable $a$ and $b$.

  \begin{theorem}\label{thm:common}
    Let $r\ge1$ be an integer, $0<\kappa<\mu$ and $G\in C^r([0,1];\R^m)$.
    Assuming \eqref{eq:spec}, we define the matrices
    \begin{align}
     M_\eps:={}&P_L^\top D_\eps^{\rm tr}P_L+P_R^\top D_\eps^{\rm tr}P_R
           -P_R^\top K_\eps^{\rm tr}P_L-P_L^\top K_\eps^{\rm tr}P_R,
           \label{eq:Me}\\
     M_0:={}&P_L^\top S P_L+P_R^\top S P_R.\label{eq:M0}
    \end{align}
    At a fixed $\eps>0$, the transmission problem \eqref{eq:ode}, \eqref{eq:trans}
    is uniquely solvable if and only if $M_\eps$ is invertible.
    If $M_0$ is invertible, then $M_\eps^{-1}$ is uniformly bounded for all
    sufficiently small $\eps$ and the solution of the transmission problem has
    an exact decomposition
    \begin{equation}\label{eq:decomp}
      V=R_\eps+E_\eps,\quad E_\eps=E_L+E_R,\quad E_L=H_La,\quad E_R=H_Rb,
    \end{equation}
    where
    \[
     \norm{R_\eps}{C^r}\lesssim\norm{G}{C^r},\qquad
     \norm{R_\eps}\infty+\eps\norm{R_\eps'}\infty\lesssim\norm{G}\infty,
    \]
    and, for $0\le j\le r$,
    \[
     |E_L^{(j)}(x)|\lesssim\norm{G}\infty\eps^{-j}\e^{-\kappa x/\eps},\qquad
     |E_R^{(j)}(x)|\lesssim\norm{G}\infty\eps^{-j}\e^{-\kappa(1-x)/\eps}.
    \]
    In particular $|a|+|b|\lesssim\norm{G}\infty$ and
    $\norm{V}\infty+\eps\norm{V'}\infty\lesssim\norm{G}\infty$.
  \end{theorem}
  \begin{proof}
    We take $R_\eps$ from Lemma~\ref{lem:kernel}. If $t$ is the vector of
    common interface values, the value constraints give
    \[
      a=P_Lt-R_\eps(0),\qquad b=P_Rt-R_\eps(1).
    \]
    The remaining derivative constraints are then
    \begin{equation}\label{eq:matchrhs}
      M_\eps t=\mathcal J_\eps(R_\eps(0),R_\eps(1))
               -\eps\left(P_R^\top R_\eps'(1)-P_L^\top R_\eps'(0)\right)
    \end{equation}
    and invertibility of $M_\eps$ gives existence and uniqueness directly.
    Should there be a nonzero vector in $\ker M_\eps$, we get a nonzero
    homogeneous solution which proves necessity.

    Moreover, we have
    \[
       D_\eps^{\rm tr}=S(I+T^2)(I-T^2)^{-1},\qquad
       K_\eps^{\rm tr}=2ST(I-T^2)^{-1}.
    \]
    Thus we obtain $M_\eps=M_0+\ord{\e^{-\kappa/\eps}}$ and $M_0$ is the limit
    of $M_\eps$ for $\eps\to 0$. The inverse of $M_\eps$ is uniformly bounded
    for sufficiently small $\eps$ if $M_0$ is invertible, by a Neumann series argument.

    Finally, the right side of \eqref{eq:matchrhs} is $\ord{\norm{G}\infty}$,
    so the regular-part and layer estimates now prove every bound.
  \end{proof}

  \begin{remark}
    We consider $m=2$. Here $M_0=S_{22}+S_{11}>0$, so from \eqref{eq:spec} alone
    existence and the solution decomposition follow for small $\eps$.
    For more cells, the condition $\det M_0\neq 0$ is additional for uniform bounds.
    For $\eps$ fixed outside the small-parameter range, the test is $\det M_\eps\ne0$.

    The decomposition of $V$ is exact, but its regular part $R_\eps$ depends on the
    chosen extension of $G$ and in general it is not $C^{-1}G$.
  \end{remark}
  \begin{remark}[Dirichlet versus transmission solvability]
    For $m=2$ and $\eps=1$, we consider
    \[
      C=\begin{pmatrix}1&-c\\0&1\end{pmatrix},\qquad c=\e^3-\e^{-1}.
    \]
    The homogeneous Dirichlet problem for \eqref{eq:ode} is uniquely solvable by
    successively solving two scalar Dirichlet problems, and $\sigma(C)=\{1\}$.
    Nevertheless, the homogeneous transmission problem has a nonzero solution:
    We set $h_L(x)=\sinh(1-x)/\sinh1$ and $h_R(x)=\sinh x/\sinh1$, and take $w$ to solve
    $-w''+w=h_L$ with $w(0)=w(1)=0$. Then we set
    \[
      V=(h_R+cw,h_L)^\top,\rarrow -V''+CV=0,\quad V(0)=(0,1)^\top,\quad V(1)=(1,0)^\top.
    \]
    The choice of $c$ yields $v_1'(1)=v_2'(0)$, so $V$ is a nonzero homogeneous
    transmission solution and $M_1=0$. In contrast,
    $M_0=S_{22}+S_{11}=2>0$ -- this does not contradict conclusion for sufficiently
    small $\eps$ stated above.
  \end{remark}

  \subsection{Variable coefficient matrices}\label{ssec:variable}
  We will now extend the solution decomposition to variable matrices
  under the pointwise spectral condition \eqref{eq:specpoint}.
  Analogously to the previous case, we define the unique principal square root
  $S(x):=C(x)^{1/2}$ with spectrum in the right half plane and set
  \[
   \mu: =\min_{x\in[0,1]}\min_{\lambda\in\sigma(S(x))}\Re\lambda>0.
  \]
  We will again obtain a condition for uniform solvability for sufficiently small $\eps$.
  Solvability for any $0<\eps\leq 1$ will later be provided under
  the stronger coercivity condition~\eqref{eq:coercive}.

  We start with the regular part and extend $G$ to $\R$ as in the proof of
  Lemma~\ref{lem:kernel}, with both the $L^\infty$ and $C^r$ extension bounds
  stated there. For any $0<\kappa<\mu$, we choose $\kappa<\beta<\mu$. We extend $C$ as a
  bounded $C^r$ matrix on $\R$, constant outside a bounded interval, so that every
  eigenvalue of its principal square root has real part greater than $\beta$.
  Such an extension can be obtained by extending $C$ locally at each
  endpoint and then smoothly flattening it within a sufficiently small neighbourhood.
  The extension remains close to the endpoint value there, so continuity of the
  spectrum preserves the strict spectral margin.

  \begin{lemma}\label{lem:variable-inverse}
    Let $r\geq 1$ be an integer, $0<\kappa<\mu$ and $C\in C^r([0,1];\R^{m\times m})$. Assuming \eqref{eq:specpoint}
    and above extension of $C$ to $\R$, there is an $\eps_*>0$
    such that, for $0<\eps\leq\eps_*$ and $\nu\in\{0,\kappa,-\kappa\}$,
    the extended operator $L_\eps$ is invertible from
    $w_{\nu,\eps}^{-1}W^{2,\infty}(\R;\R^m)$ to
    $w_{\nu,\eps}^{-1}L^\infty(\R;\R^m)$, where
    $w_{\nu,\eps}(x)=\e^{\nu x/\eps}$. Its inverse satisfies
    \begin{equation}\label{eq:variable-spectral-inverse}
      \norm{w_{\nu,\eps}U}{L^\infty(\R)}
      +\eps\norm{w_{\nu,\eps}U'}{L^\infty(\R)}
      \lesssim\norm{w_{\nu,\eps}F}{L^\infty(\R)},
      \qquad L_\eps U=F.
    \end{equation}
  \end{lemma}
  \begin{proof}
    For any frozen value $C_j=C(x_j)$, we set $S_j=C_j^{1/2}$ and
    $
      K_j(z)=\frac1{2\eps}S_j^{-1}\e^{-|z|S_j/\eps}.
    $
    For either sign, we use the weighted supremum norm
    $
      \norm{F}{\infty,\pm\kappa}
          :=\bignorm{\e^{\pm\kappa x/\eps}F}{L^\infty(\R)}.
    $
    The corresponding scaled norm for $U$ is
    $
      \norm{U}{X_{\eps,\pm\kappa}}
        :=\norm{U}{\infty,\pm\kappa}+\eps\norm{U'}{\infty,\pm\kappa}.
    $
    Choose $\kappa<\beta'<\beta$. A common contour representation gives
    $\norm{\e^{-tS_j}}{}\lesssim\e^{-\beta't}$ uniformly in the compact
    family of frozen matrices. Together with uniform bounds on $S_j$ and
    $S_j^{-1}$, this gives uniform weighted $L^1$ bounds for $K_j$ and
    $\eps K_j'$. Thus convolution maps each corresponding weighted data space
    to $X_{\eps,\pm\kappa}$. In the unweighted case we write
    $\norm{U}{X_\eps}=\norm{U}{L^\infty(\R)}+\eps\norm{U'}{L^\infty(\R)}$.

    To pass from frozen coefficients to variable coefficients, we cover the line by
    finitely many overlapping sets on which $C$ varies by $\ord{\delta}$. We can use
    unbounded outer sets where $C$ is constant. We choose a smooth partition $\chi_j$
    and cutoffs $\eta_j$ supported in these sets, with $\eta_j=1$ on $\operatorname{supp}\chi_j$,
    and derivatives bounded by $\ord{\delta^{-1}}$ and $\ord{\delta^{-2}}$.
    We choose the cover with overlap bounded independently of $\delta$,
    and require the enlarged support of each $\chi_j$ to lie in the region on
    which $\norm{C-C_j}{}\lesssim\delta$. The same derivative bounds hold for
    the partition and the cutoffs. The implied constants may depend on the
    fixed extension of $C$, but not on $\delta$ or $\eps$.
    Next we estimate the parametrix
    \[
      \mathcal Q_\eps F=\sum_j\chi_j [K_j*(\eta_j F)]=:\sum_j\chi_j v_j.
    \]
    Since $\sum_j\chi_j=1$ and
    $\chi_j\eta_j=\chi_j$, the residual of the parametrix is
    \[
      \sum_j\left[\chi_j(C-C_j)v_j
        -\eps^2\bigl(2\chi_j'v_j'+\chi_j''v_j\bigr)\right].
    \]
    We set $\rho_{\delta,\eps}=\delta+\eps/\delta+\eps^2/\delta^2$ and
    take $\nu\in\{0,\kappa,-\kappa\}$, with $\norm{\cdot}{\infty,0}$
    denoting the ordinary supremum norm and $X_{\eps,0}=X_\eps$.
    For $\nu\in\{0,\kappa,-\kappa\}$, the matrix-exponential
    bound yields, uniformly in $j$, $\delta$ and $\eps$,
    \[
      \int_{\R}\e^{\nu z/\eps}\bigl(|K_j(z)|+\eps|K_j'(z)|\bigr)\,\mathrm dz
      \lesssim \int_{\R}\eps^{-1}\e^{-(\beta'-|\nu|)|z|/\eps}\,\mathrm dz
      \lesssim 1.
    \]
    Consequently $\|v_j\|_{X_{\eps,\nu}}\leq C\|F\|_{\infty,\nu}$.
    On the support of $\chi_j$, the coefficient difference contributes
    $C\delta\|F\|_{\infty,\nu}$, and the two cutoff terms contribute
    $C(\eps/\delta+\eps^2/\delta^2)\|F\|_{\infty,\nu}$. At any point
    only a bounded number of these terms is nonzero, independently of the
    number of patches.
    The weighted kernel bounds and bounded overlap give
    \[
      \norm{L_\eps\mathcal Q_\eps F-F}{\infty,\nu}
        \lesssim \rho_{\delta,\eps}\norm{F}{\infty,\nu}.
    \]
    For the converse estimate, apply the frozen inverse to
    $\eta_jU$ and multiply the result by $\chi_j$. Its forcing is
    \[
      \eta_j L_\eps U+\eta_j(C_j-C)U
      -\eps^2(2\eta_j'U'+\eta_j''U).
    \]
    Since $\sum_j\chi_j=1$, the kernel bounds, bounded overlap of the
    $\chi_j$, and their derivative bounds give, provided $\eps\leq\delta$,
    \[
      \norm{U}{X_{\eps,\nu}}
        \lesssim \norm{L_\eps U}{\infty,\nu}
                 +\rho_{\delta,\eps}\norm{U}{X_{\eps,\nu}},
    \]
    where the implicit constants are independent of $\delta$, $\eps$ and the number of patches.
    We choose $\delta$ small and then
    $\eps$ small.
    The first estimate and a Neumann series give a right inverse, and the
    second gives injectivity. Consequently $L_\eps$ has a whole-line inverse
    satisfying \eqref{eq:variable-spectral-inverse}, both unweighted and with
    either exponential weight. These estimates are valid for bounded data,
    with derivatives understood in the almost-everywhere sense if necessary.
    Taking weighted norms in the equation $-\eps^2U''+CU=F$ also gives
    \[
       \eps^2\norm{w_{\nu,\eps}U''}{L^\infty(\R)}
       \leq \norm{C}{L^\infty(\R)}
          \norm{w_{\nu,\eps}U}{L^\infty(\R)}
          +\norm{w_{\nu,\eps}F}{L^\infty(\R)}.
    \]
    Thus the right inverse maps into the stated weighted $W^{2,\infty}$
    space. Conversely, every element of that space has finite
    $X_{\eps,\nu}$ norm for fixed $\eps>0$, so the left estimate
    proves injectivity there.
  \end{proof}

  \begin{lemma}\label{lem:variable-regular}
    Under the assumptions of Lemma~\ref{lem:variable-inverse}, let
    $G\in C^r([0,1];\R^m)$ and let $R_\eps$ be the whole-line solution
    corresponding to the extension of $G$ described above.
    Its restriction to $[0,1]$ satisfies
    for $0<\eps\leq\eps_*$
    \[
      \norm{R_\eps}{C^r}\lesssim\norm{G}{C^r},\qquad
      \norm{R_\eps}\infty+\eps\norm{R_\eps'}\infty\lesssim\norm{G}\infty.
    \]
  \end{lemma}
  \begin{proof}
    Let $R_\eps$ be the whole-line solution for the extended $G$. From
    \eqref{eq:variable-spectral-inverse}, we obtain its $L^\infty$ and scaled
    first-derivative bounds. To obtain the unscaled higher-derivative bounds,
    we use the difference quotient $D_h f(x)=(f(x+h)-f(x))/h$. Subtracting
    the equations at $x+h$ and $x$ gives
    \[
      L_\eps(D_hR_\eps)(x) = D_hG(x)-(D_hC)(x)R_\eps(x+h).
    \]
    The right-hand side is uniformly bounded in $h$, so the whole-line inverse
    estimate and passage to the limit as $h\to0$ give
    \[
      \norm{R_\eps'}{L^\infty(\R)}
        \lesssim \norm{G'}{L^\infty(\R)}+\norm{C'}{L^\infty(\R)}\norm{R_\eps}{L^\infty(\R)}
        \lesssim \norm{G}{C^1(\R)}.
    \]
    For $1\leq j\leq r$, differentiation of the equation gives
    \[
       L_\eps R_\eps^{(j)}
         =  G^{(j)}-\sum_{\ell=1}^j\binom{j}{\ell} C^{(\ell)}R_\eps^{(j-\ell)}.
    \]
    The right-hand side involves only lower derivatives of $R_\eps$.
    Thus, applying the inverse estimate and the above argument inductively, we obtain
    $\norm{R_\eps^{(j)}}{L^\infty(\R)}\lesssim\norm{G}{C^j(\R)}$. At each step the
    formal differentiation is justified by applying difference quotients to the
    preceding equation, as above, and passing to the limit.
  \end{proof}

  \begin{theorem}\label{thm:variable-spectral}
    Let $r\geq 1$ be an integer, $0<\kappa<\mu$, $C\in C^r([0,1];\R^{m\times m})$ and
    $G\in C^r([0,1];\R^m)$. Assuming \eqref{eq:specpoint},
    we define the matrix
    \[
      M_0^{\rm var}=P_L^\top S(0)P_L+P_R^\top S(1)P_R.
    \]
    For a fixed $\eps>0$ for which the variable-coefficient Dirichlet problem for
    $L_\eps$ with zero right-hand side is uniquely solvable, we denote its
    homogeneous layer functions with endpoint values $(I,0)$ and $(0,I)$ by
    $H_L,H_R$, respectively.
    We define the matching matrix by
    \begin{equation}\label{eq:variable-exact-matching}
       M_\eps^{\rm var}=\eps\left( P_R^\top(H_LP_L+H_RP_R)'(1)
                                  -P_L^\top(H_LP_L+H_RP_R)'(0)\right).
    \end{equation}
    Then, at each such fixed $\eps$, the transmission problem is uniquely solvable
    if and only if $M_\eps^{\rm var}$ is invertible.
    If $M_0^{\rm var}$ is invertible, then $(M_\eps^{\rm var})^{-1}$ is uniformly
    bounded for all sufficiently small $0<\eps<\eps_*$, for some $\eps_*$ and the
    solution of the transmission problem has the exact decomposition \eqref{eq:decomp},
    where
    \[
     \norm{R_\eps}{C^r}\lesssim\norm{G}{C^r},\qquad
     \norm{R_\eps}\infty+\eps\norm{R_\eps'}\infty\lesssim\norm{G}\infty,
    \]
    and, for $0\le j\le r$,
    \[
     |E_L^{(j)}(x)|\lesssim\norm{G}\infty\eps^{-j}\e^{-\kappa x/\eps},\qquad
     |E_R^{(j)}(x)|\lesssim\norm{G}\infty\eps^{-j}\e^{-\kappa(1-x)/\eps}.
    \]
  \end{theorem}
  \begin{proof}
    We fix $0<\kappa<\mu$ and take the extension and whole-line inverse from
    Lemma~\ref{lem:variable-inverse}, with $\kappa<\beta<\mu$ as in its
    proof. Lemma~\ref{lem:variable-regular} supplies the regular particular solution $R_\eps$.

    For the layer functions we choose $\chi\in C^\infty([0,1])$ equal to
    one near $0$ and zero near $1$, and set $W_L(x)=\chi(x)\e^{-xS(0)/\eps}a$ for
    $x\geq 0$, extending $\chi$ by zero for $x>1$. This is a frozen-coefficient
    version of the left layer function in the constant-coefficient case.
    The coefficient difference satisfies $|C(x)-C(0)|\lesssim x$ near zero.
    For a decay rate strictly between $\kappa$ and $\beta$,
    the uniform matrix-exponential bounds give
    \[
       \sup_{x\geq 0} \e^{\kappa x/\eps}|L_\eps W_L(x)|\lesssim\eps|a|.
    \]
    The terms involving derivatives of $\chi$ are exponentially small.
    We extend the residual by zero to $x<0$ and subtract its whole-line inverse
    from $W_L$ on $x\geq 0$.
    If $Z_L=L_\eps^{-1}(L_\eps W_L)$ denotes this correction,
    the weighted inverse estimate gives
    \[
       \|Z_L\|_{\infty,\kappa}+\eps\|Z_L'\|_{\infty,\kappa}
       \lesssim\eps|a|.
    \]
    In particular, its value and scaled derivative at $0$ are $O(\eps|a|)$.
    At $1$, both are $O(\eps\e^{-\kappa/\eps}|a|)$.
    This produces a homogeneous layer function $U_La$
    on $(0,1)$ with
    \[
      U_L(0)=I+\ord{\eps},\quad
      U_L(1)=\ord{\eps \e^{-\kappa/\eps}},\quad
       -\eps U_L'(0)=S(0)+\ord{\eps},
    \]
    and
    \[
      |U_L^{(j)}(x)a|\lesssim\eps^{-j}\e^{-\kappa x/\eps}|a|,
       \qquad j\in\{0,1\}.
    \]
    We construct the right-hand layer function $U_R$ analogously, using the opposite weight.
    The combined endpoint-value map of $(U_L,U_R)$ is $I+\ord{\eps}$, with exponentially
    small off-diagonal blocks. Its inverse defines exact homogeneous Dirichlet layer
    functions $H_L,H_R$, with endpoint values $(I,0)$ and $(0,I)$, respectively.
    These $2m$ functions form a basis of the homogeneous solution space, so the
    zero-Dirichlet problem is uniquely solvable for sufficiently small $\eps$.
    The diagonal blocks of the inverse endpoint map are
    $I+O(\eps)$ and its off-diagonal blocks are $O(\eps\e^{-\kappa/\eps})$.
    Thus each normalised left profile consists of a uniformly bounded
    multiple of $U_L$ and an $O(\eps\e^{-\kappa/\eps})$ multiple of $U_R$,
    with the analogous statement on the right.
    The above decay estimates persist after this normalisation.
    For instance, $\e^{-\kappa/\eps}\e^{-\kappa(1-x)/\eps}\leq \e^{-\kappa x/\eps}$ on $[0,1]$.
    Moreover, we have
    \begin{align*}
     -\eps H_L'(0)&=S(0)+\ord{\eps},&
      \eps H_R'(1)&=S(1)+\ord{\eps},\\
      \eps H_L'(1)&=\ord{\e^{-\kappa/\eps}},&
      \eps H_R'(0)&=\ord{\e^{-\kappa/\eps}}.
    \end{align*}
    Differentiating $\eps^2H''(x)=C(x)H(x)$ gives the stated estimates
    for all $0\le j\le r$.
    Indeed, for $k\leq r-2$,
    \[
       \eps^2H^{(k+2)}=\sum_{\ell=0}^{k}\binom{k}{\ell}
          C^{(\ell)}H^{(k-\ell)},
    \]
    and induction, bounded coefficient derivatives and $0<\eps\leq1$
    give the same envelope multiplied by $\eps^{-(k+2)}$.

    Finally, we impose the transmission conditions. For a fixed $\eps$ for
    which the zero-Dirichlet problem is uniquely solvable, let $R_\eps$
    be any particular solution of the inhomogeneous equation. The value
    constraints give
    \[
       a=P_Lt-R_\eps(0),\qquad b=P_Rt-R_\eps(1).
    \]
    With
    \[
       \mathcal D_\eps W:=\eps\bigl(P_R^\top W'(1)-P_L^\top W'(0)\bigr),
    \]
    the remaining condition is $M_\eps^{\rm var}t=b_\eps$, where
    \[
       b_\eps=\mathcal D_\eps\bigl(H_LR_\eps(0)+H_RR_\eps(1)-R_\eps\bigr).
    \]
    Thus the transmission problem is uniquely solvable if and only if
    $M_\eps^{\rm var}$ is invertible.

    For sufficiently small $\eps$, we take the whole-line particular solution
    from Lemma~\ref{lem:variable-regular}. The endpoint estimates and the
    bounds on $R_\eps$ give
    \[
       M_\eps^{\rm var}=M_0^{\rm var}+\ord{\eps},\qquad
       |b_\eps|\lesssim\norm{G}\infty.
    \]
    The invertibility of $M_0^{\rm var}$ therefore yields a uniformly bounded
    inverse of $M_\eps^{\rm var}$, so that
    $
       |t|+|a|+|b|\lesssim\norm{G}\infty.
    $
    The stated layer estimates and unique solvability follow.
  \end{proof}
  \begin{remark}
    The pointwise spectral condition \eqref{eq:specpoint} alone does not guarantee
    the matching condition, even when $m=2$. In contrast to the constant coefficient
    case, the two contributions to $M_0^{\rm var}$ come from different endpoint matrices.
    In applications we first form the folded matrix $C$ from
    the scalar coefficients and evaluate its principal square roots at the
    endpoints. We then assemble $M_0$ or $M_0^{\rm var}$ and check its
    invertibility, for example by computing its smallest singular value.
    The estimates can depend on the norm of the inverse of this limiting
    matching matrix.
    At a fixed parameter value, the corresponding exact
    matching matrix gives the solvability criterion stated above.

  \end{remark}
  \subsection{Coercivity and uniform decomposition}\label{ssec:coercive}
  We now assume the stronger coercivity condition~\eqref{eq:coercive}.
  This condition implies the pointwise spectral condition~\eqref{eq:specpoint}:
  For any $x\in[0,1]$, let $\lambda\in\sigma(C(x))$ and $z\in\C^m\setminus\{0\}$ be a corresponding
  eigenvector. Then \eqref{eq:coercive} gives
  \[
     \Re\lambda\,|z|^2
     =\Re\bigl(z^*C(x)z\bigr)
     = z^*C_s(x)z
     \geq \gamma |z|^2
     \rarrow
     \Re\lambda\geq\gamma>0.
  \]
  In particular, $C(x)$ has no eigenvalues in $(-\infty,0]$,
  which is \eqref{eq:specpoint}.
  Coercivity also implies invertibility of $M_0^{\rm var}$. To see this, we fix an endpoint
  $x_0\in\{0,1\}$, set $S_0:=C(x_0)^{1/2}$ and define
  $w(y)=\e^{-yS_0}z$ for $z\in\R^m$.
  Then we have
  \[
     z^\top S_0z
       =\int_0^\infty
            \bigl(|w'|^2+w^\top C_s(x_0)w\bigr)\dy>0,
            \quad z\neq 0.
  \]
  Choosing $z=P_Lt$ or $z=P_Rt$ for $t\in\R^{m-1}\setminus\{0\}$ and $x_0=0$ or $x_0=1$ gives
  \[
     t^\top M_0^{\rm var}t
       = (P_Lt)^\top S(0)P_Lt + (P_Rt)^\top S(1)P_Rt>0.
  \]
  Thus, $M_0^{\rm var}$ is invertible.

  Let $X_g$ consist of all $U\in H^1(0,1;\R^m)$ satisfying
  \eqref{eq:bc} for some $t\in\R^{m-1}$, and let $X_0$ denote the
  corresponding space for homogeneous endpoint data. After lifting we
  seek $V\in X_0$. With the inner product in $L^2(0,1;\R^m)$ we set
  \[
    a_\eps(U,Z)=\eps^2(U',Z')+(CU,Z),\qquad
    \norm{U}\eps^2=\eps^2\norm{U'}{L^2}^2+\norm{U}{L^2}^2.
  \]
  Integration by parts shows that the weak formulation
  $a_\eps(V,Z)=(G,Z)$ for all $Z\in X_0$ is equivalent to the strong
  transmission problem. Here the value constraints are built into $X_0$, while
  the derivative constraints are the natural endpoint conditions.

  We now strengthen the conclusion of Theorem~\ref{thm:variable-spectral}.
  We show that it holds for all $0<\eps\leq 1$, without a separate matching assumption,
  and gives the explicit decay rate $\sqrt\gamma$. Its direct coercive proof is also the
  basis for the finite element stability analysis in Section~\ref{sec:energy}.

  \begin{theorem}\label{thm:variable}
    Let $r\geq 1$ be an integer and $C,G\in C^r([0,1])$ satisfying \eqref{eq:coercive}.
    Then for every $0<\eps\leq 1$ the transmission problem \eqref{eq:ode},\eqref{eq:trans}
    has a unique solution and an exact decomposition \eqref{eq:decomp}, with
    \[
     \norm{R_\eps}{C^r}\lesssim\norm{G}{C^r},
    \]
    and
    \begin{align*}
      \norm{R_\eps}\infty+\eps\norm{R_\eps'}\infty
        &\lesssim\norm{G}\infty,\\
      |E_L^{(j)}(x)|&\lesssim\norm{G}\infty\eps^{-j}\e^{-\kappa x/\eps},\\
      |E_R^{(j)}(x)|&\lesssim\norm{G}\infty\eps^{-j}\e^{-\kappa(1-x)/\eps},
    \end{align*}
    for $0\leq j\leq r$ and $\kappa=\sqrt{\gamma}$.
    Here the layer functions solve the variable-coefficient homogeneous Dirichlet problems.
    The explicit formula \eqref{eq:profiles} is used only when $C$ is constant.
  \end{theorem}
  \begin{proof}
    The bilinear form $a_\eps$ is bounded and coercive on $X_0$, since
    \[
      a_\eps(U,U)
       \geq \eps^2\norm{U'}{L^2}^2+\gamma\norm{U}{L^2}^2
       \geq \min(1,\gamma)\norm{U}\eps^2.
    \]
    The Lax--Milgram lemma gives a unique weak solution, hence a unique transmission solution.
    For the whole-line construction we use an extension of $C$ as in Lemma~\ref{lem:variable-inverse},
    chosen additionally so that its symmetric part is bounded below by $\gamma/2$.
    This is possible by taking the local endpoint extensions and flattening sufficiently
    close to the endpoints. Then continuity preserves both this bound and the spectral
    margin required in the lemma. We also extend $G$ in $C^r$ as above and
    seek a bounded whole-line particular solution $R_\eps$.
    The whole-line comparison argument below uses the lower bound $\gamma/2$.
    The original bound $\gamma$ on $[0,1]$ is retained for the layer estimates.

    To establish the required whole-line bounds for every $0<\eps\leq 1$,
    we set $\gamma_0=\gamma/2$. If $L_\eps U=F$ on $\R$, regularising $|U|$
    by $r_\eta=(|U|^2+\eta^2)^{1/2}$ gives

    \[
      r_\eta'=\frac{U^\top U'}{r_\eta},\qquad
      r_\eta''=\frac{|U'|^2+U^\top U''}{r_\eta}
               -\frac{(U^\top U')^2}{r_\eta^3}
             \geq \frac{U^\top U''}{r_\eta},
    \]
    where the inequality follows from a Cauchy–Schwarz inequality. Now suppose
    \[
      -\varepsilon^2U''+CU=F, \qquad C_s\ge\gamma_0 I.
    \]
    Using $U^\top C U\geq\gamma_0|U|^2$, we obtain
    \begin{align*}
       -\eps^2r_\eta''+\gamma_0r_\eta
         &\leq \frac{U^\top F}{r_\eta}
               +\gamma_0\frac{\eta^2}{r_\eta}
          \leq |F|+\gamma_0\eta.
    \end{align*}
    For bounded continuous $F$, we solve $L_\eps U_R=F$ on
    $(-R,R)$ with zero endpoint values. Coercivity and Lax--Milgram give a
    unique solution, and the differential equation gives the regularity needed
    for scalar comparison. Applying a comparison principle to $r_\eta$ and then letting
    $\eta\downarrow0$, we obtain
    \[
       \norm{U_R}{L^\infty(-R,R)}\leq
       \gamma_0^{-1}\norm{F}{L^\infty(\R)}.
    \]
    For each fixed $\eps$, the equation and this bound give uniform local
    bounds on $U_R''$ as $R\to\infty$. Local compactness and a diagonal
    subsequence therefore yield a bounded whole-line solution with the same
    supremum bound. To prove uniqueness, we apply a scalar comparison principle to a
    bounded homogeneous solution $U$ on $(-R,R)$.
    On it we have
    \[
       |U(x)|\leq \norm{U}{L^\infty(\R)}\frac{\cosh(\sqrt{\gamma_0}\,x/\eps)}
               {\cosh(\sqrt{\gamma_0}\,R/\eps)}
    \]
    Letting $R\to\infty$ at fixed $x$ gives $U=0$.
    The resulting supremum estimate is independent of $\eps$.
    Differentiating the equation yields
    \[
       L_\eps R_\eps^{(j)}
         =  G^{(j)}-\sum_{k=1}^j\binom{j}{k} C^{(k)}R_\eps^{(j-k)}.
    \]
    Comparison and induction bound the derivatives through $r$ uniformly.
    Also, the equation and the supremum bound imply
    $\eps^2\norm{R_\eps''}{L^\infty(\R)}\lesssim\norm{G}{L^\infty(\R)}$.
    The whole-line interpolation inequality then gives
    $\eps\norm{R_\eps'}{L^\infty(\R)}\lesssim\norm{G}{L^\infty(\R)}$.
    The differentiated equations can equivalently be justified by difference
    quotients and passage to the limit.

    We construct $H_L,H_R$ by their Dirichlet data. A comparison with
    $|a|\e^{-\sqrt{\gamma} x/\eps}$ bounds $H_La$ and a reflection bounds $H_Rb$.
    For the first derivative, we apply a one-dimensional
    interpolation inequality on an interval $I_x\subset[0,1]$ of length
    $\eps$ containing $x$. With $E=H_La$, this gives
    \[
       |E'(x)|\lesssim \eps^{-1}\norm{E}{L^\infty(I_x)}
                         +\eps\norm{E''}{L^\infty(I_x)}.
    \]
    Since $\eps^2E''=CE$ and the exponential envelope varies by at most
    the fixed factor $\e^{\sqrt\gamma}$ on $I_x$, we obtain
    $|E'(x)|\lesssim\eps^{-1}|a|\e^{-\sqrt\gamma x/\eps}$.
    The right profile is handled by reflection.
    For $2\leq j\leq r$, differentiation of
    $\eps^2E''=CE$ gives
    \[
      \eps^2 E^{(j)}
        =\sum_{k=0}^{j-2}\binom{j-2}{k}C^{(k)}E^{(j-2-k)}.
    \]
    The bounds for $E$ and $E'$ start an induction. If the asserted bound
    holds through order $j-1$, each term on the right is bounded by a
    multiple of $|a|\eps^{-(j-2-k)}\e^{-\sqrt\gamma x/\eps}$. Since
    $0<\eps\leq1$, division by $\eps^2$ yields
    $|E^{(j)}(x)|\lesssim |a|\eps^{-j}\e^{-\sqrt\gamma x/\eps}$.
    The constants depend on $j$ and the coefficient bounds, but not on
    $\eps$ or $a$. The same induction applies to the right profile.

    It remains to bound the amplitudes uniformly. We set $H_t=H_LP_Lt+H_RP_Rt$ and
    define the matrix $M_\eps$ by $M_\eps t=\eps(P_R^\top H_t'(1)-P_L^\top H_t'(0))$.
    We use integration by parts, coercivity of the bilinear form and the scaled
    endpoint trace inequality to get
    \[
       \eps t^\top M_\eps t
         =a_\eps(H_t,H_t)
         \geq c\norm{H_t}\eps^2
         \geq c'\eps|t|^2.
    \]
    For the last inequality, the one-dimensional trace estimate
    and Young's inequality yield, for $0<\eps\leq1$,
    \[
       \eps\bigl(|U(0)|^2+|U(1)|^2\bigr)
       \lesssim \norm{U}{L^2}^2+\eps^2\norm{U'}{L^2}^2
       =\norm{U}\eps^2.
    \]
    We apply this to $H_t$, whose endpoint values are $P_Lt$ and $P_Rt$.
    Both insertion maps preserve the Euclidean norm of $t$.
    Thus $M_\eps^{-1}$ is uniformly bounded. Value matching gives
    $a=P_Lt-R_\eps(0)$ and $b=P_Rt-R_\eps(1)$. With
    $W=H_LR_\eps(0)+H_RR_\eps(1)$, derivative matching gives directly
    \[
      M_\eps t=\eps\left( P_R^\top\bigl(W'(1)-R_\eps'(1)\bigr)
                         -P_L^\top\bigl(W'(0)-R_\eps'(0)\bigr)\right).
    \]
    The scaled derivative bounds for $R_\eps$, $H_L$ and $H_R$
    show that the right-hand side is bounded uniformly by a multiple of
    $\norm{G}\infty$. The uniform bound on $M_\eps^{-1}$ and value matching
    therefore give $|t|+|a|+|b|\lesssim\norm{G}\infty$. The profile estimates
    complete the proof.
  \end{proof}

\section{Numerical analysis}\label{sec:analysis}
\subsection{Common layer-adapted meshes}\label{sec:mesh-common}
  We fix an integer $p\geq1$ and assume
  $G\in C^{p+1}([0,1];\R^m)$. For the decomposition and interpolation
  estimates, we use one of the following sets of assumptions from
  Section~\ref{sec:decomp}:
  \begin{itemize}
    \item $C$ is constant, satisfies \eqref{eq:spec}, and the matching
    matrix $M_0$ in Theorem~\ref{thm:common} is invertible. We consider
    sufficiently small $\eps>0$ and fix $0<\kappa<\mu$ as in that theorem.
    \item $C\in C^{p+1}([0,1];\R^{m\times m})$ satisfies the pointwise
    spectral condition \eqref{eq:specpoint}, and $M_0^{\rm var}$ in
    Theorem~\ref{thm:variable-spectral} is invertible. We consider
    sufficiently small $\eps>0$ and fix $0<\kappa<\mu$ as in that theorem.
    \item $C\in C^{p+1}([0,1];\R^{m\times m})$ satisfies the coercivity
    condition \eqref{eq:coercive}. We consider $0<\eps\leq1$ and fix
    $0<\kappa\leq\sqrt\gamma$.
  \end{itemize}
  The sufficiently small parameter ranges may depend on the fixed coefficient
  data and the matching hypotheses, but not on the mesh. The implicit constants
  may depend on $p$, $m$, the fixed decay rate, the relevant coefficient and
  inverse bounds, and the fixed mesh parameters. They are independent of
  $\eps$, $N$ and the element lengths. The solution decomposition gives
  \begin{equation}\label{eq:fem-decomp}
    \begin{aligned}
      \norm{R_\eps}{C^{p+1}}
         &\lesssim M,\qquad M=\norm{G}{C^{p+1}},\\
      |E_L^{(j)}(x)|+|E_R^{(j)}(1-x)|
         &\lesssim M\eps^{-j}\e^{-\kappa x/\eps},\quad 0\le j\le p+1.
    \end{aligned}
  \end{equation}
  Should the original problem \eqref{eq:scalar} have been given with nonhomogeneous
  boundary conditions, $M$ includes the lifted right-hand side.

  We use the same reference mesh $\mathcal T$ for every component.
  Its nodes $0=x_0<\dots<x_n=1$ correspond to the physical nodes
  $s_i(x_j)$ on cell $I_i$. Each shift within the domain maps an element
  to the element with the same local index in the target cell.
  We denote the prescribed number of elements before subdivision by $N$
  and the actual number per cell by $n$.

  For $\sigma\geq p+1$ we choose the monitor exponent
  $\alpha=\kappa/\sigma$ and set $q=1/\alpha$.
  Then the prototypical layer functions are
  \[
     B_L(x)=\e^{-\kappa x/\eps},\qquad
     B_R(x)=\e^{-\kappa(1-x)/\eps},
     \qquad b_L=B_L^{1/\sigma},\quad b_R=B_R^{1/\sigma}.
  \]
  We measure the resolution of the regular part and both layers by
  the element integrals of a monitor function, as in \cite[Chap.~2]{LinssMeshes10}.
  We set
  \begin{equation}\label{eq:common-mesh-resolution}
     \Theta
       :=\max_{K\in\mathcal T}\int_K
            \left(1+\eps^{-1}(b_L(x)+b_R(x))\right)\dx .
  \end{equation}
  We denote the maximal mesh size by $H:=\max_K h_K$ and choose $\theta$ such that $\Theta\leq \theta\leq 1+2q$.
  It follows that
  $H \leq \Theta\leq \theta$.
  In the following we will consider several families of layer-adapted meshes and give
  explicit bounds $\theta$.

  \paragraph{S-type meshes.}
  We assume that $N\geq 4$ is divisible by four and define the transition point
  \[
   \tau:=\min\{1/4,q\eps\ln N\}.
  \]
  When $\tau<1/4$, we choose a strictly increasing function $\varphi$ on $[0,1/4]$
  with $\varphi(0)=0$, $\varphi(1/4)=\ln N$ and define a mesh characterising Lipschitz
  function $\psi:=\e^{-\varphi}$. The mesh nodes are then given by
  \[
     x_j=q\eps\varphi(j/N),\qquad
     x_{N-j}=1-x_j,\qquad 0\le j\le N/4 ,
  \]
  and the remaining ones are equidistantly distributed on $[\tau,1-\tau]$, see \cite{RL99,RST08}.
  On a left fine element $K=[x_{j-1},x_j]$ with $j\leq N/4$ we have
  $b_R\leq b_L$ and
  \[
     \eps^{-1}\int_K b_L(x)\dx
       =q\bigl(\psi((j-1)/N)-\psi(j/N)\bigr)
       \leq q N^{-1}\norm{\psi'}{L^\infty(0,1/4)} .
  \]
  The right fine mesh is the reflection of the left one.
  The integral over the entire middle interval of each
  $\eps^{-1}b_L$ and $\eps^{-1}b_R$ is at most $q/N$, since $b_L(\tau)=b_R(1-\tau)=N^{-1}$
  by the choice of the transition point.

  Let
  \[
     D=\max_{1\leq j\leq N/4}\bigl(\psi((j-1)/N)-\psi(j/N)\bigr).
  \]
  Each middle-element monitor integral is at most its length plus $2q/N$.
  Since the increments sum to $1-N^{-1}$ we have $N^{-1}\lesssim D$.
  Consequently, with constants independent of $N$ and $\eps$, we have
  \begin{equation}\label{eq:stype-mesh-resolution}
     \Theta
       \lesssim H+D
       \lesssim H+N^{-1}\norm{\psi'}{L^\infty(0,1/4)}.
  \end{equation}
  The first bound can be sharper when the Lipschitz bound overestimates the
  increments sampled by the mesh.
  If desired, subdividing each fine element longer than $2/N$
  into equal pieces of length at most $2/N$ enforces
  $H\leq 2/N$ with $\ord{N}$ elements. Each new element is contained
  in an old one, so its monitor integral can only decrease.
  If an element of length $h>2/N$ is divided into
  $k=\lceil Nh/2\rceil$ equal pieces, each new piece has length
  between $1/N$ and $2/N$.
  Since $\eps\leq1$, this subdivision
  preserves a lower step bound of order $\eps/N$.

  The original \textbf{Shishkin mesh}, see also \cite{Shi90}, uses $\varphi(t)=4t\ln N$, so in the
  layer region the fine elements have length $4\tau/N$, and
  \[
     D
       =1-\e^{-4\ln N/N}
       \lesssim N^{-1}\ln N,
       \qquad H\leq 2/N,\qquad \Theta\lesssim N^{-1}\ln N.
  \]
  The \textbf{Bakhvalov--Shishkin mesh} choice is $\varphi(t)=-\ln(1-4t(1-N^{-1}))$
  and gives $\Theta\lesssim N^{-1}$ when $H\lesssim N^{-1}$.
  For example, if $\eps\leq N^{-1}$ its largest fine
  step is at most $q\eps\ln 5$.

  For any S-type choice, when $\tau=1/4$ we use the uniform mesh.
  Then on each uniform element we have $h_K=1/N$ and the monitor is at most
  $1+2\eps^{-1}$. Hence we have
  \begin{equation}\label{eq:uniform-monitor-sharp}
   \Theta
     \leq\frac{1+2\eps^{-1}}{N}
     \lesssim\frac{\ln N}{N},
  \end{equation}
  where the last inequality uses $q\eps\ln N\ge1/4$.

  \paragraph{Equidistributed Bakhvalov mesh.}
  For the classical Bakhvalov mesh, see \cite{Bakhvalov69}, we equidistribute the monitor
  $w_\eps=\max\{1,\eps^{-1}b_L,\eps^{-1}b_R\}$
  on $[0,1]$, see \cite[Chap.~2]{LinssMeshes10}, by defining
  \[
   \int_0^{x_j}w_\eps(x)\dx
       =\frac jN\int_0^1w_\eps(x)\dx,\qquad 0\leq j\leq N.
  \]
  This gives by construction a symmetric mesh.
  Integrating the exponential portions of $w_\eps$ gives logarithmically
  graded nodes in the layer region. Where $w_\eps=1$, the elements contained
  in that region are uniform. On the left half the exponential portion extends to
  $\min\{1/2,q\eps\ln(1/\eps)\}$ and the right half is its
  reflection. The monitor in \eqref{eq:common-mesh-resolution}
  is bounded by $3w_\eps$, and $\int_0^1 w_\eps\leq 1+2q$.
  Consequently we have
  \[
    \Theta\le 3(1+2q)/N
  \]
  for every $0<\eps\leq 1$, including elements that straddle a transition.

  \paragraph{Dur\'an-type mesh.}
  We combine the initial uniform and subsequent recursive
  grading of \cite{DuranLombardi06} with reflection about the midpoint and
  an adjustment of the final element. Related midpoint adjustments appear in
  \cite[Section 4]{DuranLombardiPrieto13} and \cite[Section 2.1.2]{BFLR23}.
  The stopping criterion below is chosen to guarantee the final-step bound
  used in our estimates.
  We choose a grading parameter $0<\delta\leq 1/8$.
  Starting at $x_0=0$, we set $s_j=\delta\max\{\eps,x_j\}$ and take $x_{j+1}=x_j+s_j$
  while $1/2-x_j>2s_j$.
  Otherwise let $x_{j+1}=1/2$ and stop.
  We obtain the other half of the mesh by reflection.
  The stopping rule prevents an arbitrarily short last element.
  If the preceding step was full, the remaining distance is larger
  than $s_{j-1}$ and $s_j\le(1+\delta)s_{j-1}$.
  If the midpoint is reached in the first step, its distance is at
  least $s_0$. Thus every left element $K$ with left endpoint $x_j$ satisfies
  \[
     \delta\max\{\eps,x_j\}
       \lesssim h_K
       \lesssim \delta\max\{\eps,x_j\}.
  \]
  Since $b_R\le b_L$ on the left half, its monitor integral is at most
  \[
     h_K\left(1+2\eps^{-1} \e^{-x_j/(q\eps)}\right)
       \lesssim\delta ,
  \]
  by boundedness of $\max\{1,t\}\e^{-t/q}$ for $t\geq 0$.
  The same bound holds on the right, giving
  $
    \Theta\lesssim\delta.
  $
  For $0<\eps\leq1$ and $0<\delta\leq1/8$, the number $n$
  of elements in the generated mesh satisfies
  \[
     c\,\delta^{-1}(1+\ln(1/\eps))\leq n
       \leq C\,\delta^{-1}(1+\ln(1/\eps)),
  \]
  with positive constants $c,C$ independent of $\eps$ and $\delta$.
  Indeed, when $\eps$ is sufficiently small, after
  $\lceil\delta^{-1}\rceil$ initial steps of length $\delta\eps$ we reach
  a node with $\eps\leq x_j<(1+\delta)\eps$.
  Thereafter each full step multiplies $x_j$ by $1+\delta$, so the number
  of geometric steps to reach the midpoint is comparable to
  $\ln(1/\eps)/\ln(1+\delta)$. The stopping rule changes this count by
  at most a bounded number.
  For $\eps$ bounded away from zero, the step bounds give
  $n$ between constant multiples of $\delta^{-1}$.
  Reflection doubles the count, and
  $\delta\lesssim\ln(1+\delta)\lesssim\delta$.
  Expressing $\Theta$ in terms of $n$ we obtain
  \begin{equation}\label{eq:duran-resolution}
     \Theta
       \lesssim\delta
       \lesssim\frac{1+\ln(1/\eps)}{n}.
  \end{equation}
  Thus the estimates are uniform in $\eps$ in terms of the grading
  parameter, and the element count carries a logarithm in $1/\eps$.

\subsection{Galerkin approximation in the energy norm}\label{sec:energy}
  The interpolation estimates use the decomposition \eqref{eq:fem-decomp}.
  For the Galerkin estimates in the energy and balanced norms we also
  assume \eqref{eq:coercive}. Let $X_{0,\mathcal T}$ be the subspace
  of $X_0$ consisting of continuous piecewise polynomials of degree at
  most $p$ in each component on $\mathcal T$.

  On each element we use the affine images of any fixed $p+1$ distinct
  reference interpolation nodes containing both endpoints. We denote the
  corresponding continuous degree-$p$ interpolant by $I$ and apply it componentwise.
  Alongside the energy norm $\norm{\cdot}\eps$ defined above, we also consider
  the balanced norm
  \begin{equation}\label{eq:normbal}
   \norm{U}{\rm bal}^2=\norm{U}{L^2}^2+\eps\norm{U'}{L^2}^2.
  \end{equation}
  This second norm gives an order-one derivative contribution to a unit layer
  of width $\ord{\eps}$, while the energy norm gives only order $\sqrt{\eps}$.

  \begin{theorem}[Interpolation errors]\label{prop:mesh-interp-common}
    Under \eqref{eq:fem-decomp}, we have on any mesh with upper resolution
    bound $\theta$ as in \eqref{eq:common-mesh-resolution}
    \begin{align}\label{eq:mesh-interp-common}
       \norm{V-IV}\infty+\norm{V-IV}{L^2}
         &\lesssim M\theta^{p+1},&
       \sqrt\eps\norm{(V-IV)'}{L^2}
         &\lesssim M\theta^p.
    \end{align}
    Furthermore, the interpolant preserves the value transmission conditions.
  \end{theorem}
  \begin{proof}
    Reference-element scaling gives, for $r=0,1$, the local estimates
    \begin{align*}
     \norm{(w-Iw)^{(r)}}{\infty,K}
     &\lesssim h_K^{p+1-r}\norm{w^{(p+1)}}{\infty,K},\\
     \norm{Iw}{\infty,K}&\lesssim\norm{w}{\infty,K},\qquad
     \norm{(Iw)'}{\infty,K}\lesssim h_K^{-1}\norm{w}{\infty,K},
    \end{align*}
    see, for example, \cite[Sec.~4.4]{BrennerScott08}.
    These estimates and $h_K\le\theta$ handle the regular part $R_\eps$.
    For the layer part $E_L$ we set $B(x)=\e^{-\kappa x/\eps}$ and $b=B^{1/\sigma}$.
    On a short element $K=[a,a+h_K]$, $h_K\leq\eps$, the envelopes are
    comparable throughout $K$, and
    $\theta\geq\eps^{-1}\int_K b\gtrsim(h_K/\eps)b(x)$. Consequently
    \begin{equation}\label{eq:shortinterp}
       |(E_L-IE_L)^{(r)}(x)|
         \lesssim M\eps^{-r}\theta^{p+1-r}B(x)^{1-(p+1-r)/\sigma},\quad r\in\{0,1\}.
    \end{equation}
    For $r=0$ the last exponent is nonnegative and for $r=1$ it is positive.
    Taking the supremum for $r=0$ and integrating the squared exponential
    for $r=1$ gives the asserted bounds over all short elements.

    On a long element $K=[a,a+h_K]$ with $h_K>\eps$, integration over
    its first segment of length $\eps$ gives $\theta\gtrsim b(a)$ and hence
    $B(a)\lesssim\theta^\sigma$.
    Maximum-norm stability gives $\norm{E_L-IE_L}{\infty,K}\lesssim M\theta^\sigma$ and
    the derivative inverse bound gives
    \[
     \eps\norm{(IE_L)'}{L^2(K)}^2
           \lesssim M^2(\eps/h_K)B(a)^2
           \lesssim M^2 B(a)^2.
    \]
    Let $a_0$ be the first left endpoint of a long element and
    denote the successive left endpoints by $a_\ell$. Since
    $a_\ell\geq a_0+\ell\eps$, we have
    \[
       \sum_\ell B(a_\ell)^2\leq
       \frac{B(a_0)^2}{1-\e^{-2\kappa}}\lesssim\theta^{2\sigma},
       \qquad
       \eps\int_{a_0}^1|E_L'(x)|^2\,\dx
          \lesssim M^2B(a_0)^2.
    \]
    Together with the preceding inverse bound, this gives a weighted
    derivative error of order $M\theta^\sigma$ on the long elements.
    Since $\sigma\geq p+1$ and
    $\theta\leq 1+2q$, these contributions have the required orders.
    Reflection gives the right-layer estimates. Finally we have
    $\norm{w}{L^2(0,1)}\leq\norm{w}\infty$ and endpoint interpolation preserves
    every value constraint.
  \end{proof}

  We use the weak formulation of Section~\ref{ssec:coercive}.
  Before lifting, $X_{g,\mathcal T}=L+X_{0,\mathcal T}$.
  The Galerkin solution $V_{\mathcal T}\in X_{0,\mathcal T}$ satisfies
  \begin{equation}\label{eq:galerkin}
     a_\eps(V_{\mathcal T},Z)=(G,Z)\qquad\text{for all }Z\in X_{0,\mathcal T}.
  \end{equation}
  We assume exact integration. The space enforces value matching,
  and derivative matching is a natural condition.

  Under \eqref{eq:coercive}, $a_\eps$ is uniformly coercive and bounded
  in $\norm{\cdot}\eps$, with constants $\min(1,\gamma)$ and
  $\max(1,\norm{C}\infty)$. Then the Lax--Milgram lemma and C\'ea's lemma give
  unique solvability and quasi-optimality, also for nonsymmetric $C$.
  The interpolation theorem bounds the best approximation error, and we obtain
  \begin{equation}\label{eq:galerkin-mesh-common}
   \norm{V-V_{\mathcal T}}\eps
     \lesssim M(\theta^{p+1}+\sqrt\eps\theta^p).
  \end{equation}

\subsection{Balanced-norm convergence}\label{sec:balanced-common}
  One drawback of the energy norm $\norm{\cdot}{\eps}$ is that layer components only contribute
  with $\ord{\eps^{1/2}}$, while the regular component is $\ord{1}$.
  The balanced norm $\norm{\cdot}{\rm bal}$, \eqref{eq:normbal},
  addresses this by changing the weight of the derivative term. The bilinear
  form is not uniformly coercive in this norm.

  We use a reaction projection in the middle of the mesh and interpolation near the layers.
  This technique was introduced for scalar reaction--diffusion problems in \cite{RoosSchopf15}, see also \cite{ZLBalanced21},
  and for the system case with multiple perturbation parameters there are considerations in \cite{RoosBalancedSystems18}
  and for the Dur\'an-type mesh in \cite{ALPBalanced25}. We start by defining the projection and its
  $L^\infty$-stability property.

  \begin{lemma}\label{lem:middle-proj-common}
    Let $J$ be a union of consecutive mesh elements and $Y_{\mathcal T}(J)$ be the
    continuous piecewise vector polynomials of degree at most $p$ there, with free
    endpoint values. If $C$ is Lipschitz and uniformly invertible, then,
    for $H$ sufficiently small, the projection
    \[
     \int_J(CQ_JF)\cdot Z\,dx=\int_J(CF)\cdot Z\,dx
                     \quad(Z\in Y_{\mathcal T}(J))
    \]
    is well defined and satisfies
    $\norm{Q_JF}{\infty,J}\lesssim\norm{F}{\infty,J}$.
    The constant is independent of the length of $J$, the number of its
    elements and all neighbouring step ratios.
  \end{lemma}
  \begin{proof}
    On the reference element $\widehat K=(0,1)$, we use the two endpoint
    shape functions and a fixed basis for the subspace of polynomials that
    vanish at both endpoints, which is trivial for $p=1$. The
    scalar mass matrix is positive definite, and eliminating its bubble
    block gives an endpoint Schur complement $S_p$. To determine $S_p$,
    let $\ell_0,\ell_1\in\mathbb P_p(0,1)$ be the $L^2$ representers
    of the endpoint evaluation functionals, defined by
    \[
      \int_0^1\ell_i(x)v(x)\,\dx=v(i),\qquad
      v\in\PS_p(0,1),\quad i=0,1.
    \]
    Their Gram matrix is
    \[
       T_p=\begin{pmatrix}A&B\\B&A\end{pmatrix},\qquad
       A=(p+1)^2,\quad B=(-1)^p(p+1).
    \]
    The polynomial of smallest $L^2$-norm
    with prescribed endpoint values lies in $\text{span}\{\ell_0,\ell_1\}$.
    Comparing its squared norm with the condensed quadratic form
    therefore shows that $S_p=T_p^{-1}$. Its diagonal entry $s$ is positive
    and its off-diagonal entry $t$ satisfies
    \[
     \frac{|t|}{s}=\frac{1}{p+1}<1.
    \]

    Let $K$ be an element of length $h_K$ and $x_j$ be one of its endpoints.
    For the local row associated with $x_j$, we freeze the coefficient at
    \[
     \widetilde C_{K,j}:=C(x_j),\qquad
     \norm{C-\widetilde C_{K,j}}{L^\infty(K)}
     \leq \operatorname{Lip}(C)\,h_K.
    \]
    After division by $h_K$, we write the
    local matrix and load in endpoint and bubble blocks as
    \[
       \begin{pmatrix}A_{ee}&A_{eb}\\A_{be}&A_{bb}\end{pmatrix},
       \qquad \binom{f_e}{f_b}.
    \]
    For the frozen coefficient, $A_{bb}$ is the reference bubble mass
    matrix tensored with $C(x_j)$. Its inverse is uniformly bounded because
    the reference degree is fixed and $\norm{C^{-1}}\infty$ is bounded.
    The actual normalised block differs by $\ord{h_K}$, so a Neumann series
    gives a uniform inverse for sufficiently small $H$. Eliminating the
    bubble coefficients gives
    \[
       \bigl(A_{ee}-A_{eb}A_{bb}^{-1}A_{be}\bigr)u_e
       =f_e-A_{eb}A_{bb}^{-1}f_b.
    \]
    Each normalised load block is bounded by a multiple of
    $\norm{F}{\infty,J}$, since the reference basis and $C$ are bounded.
    Thus the condensed load has the same bound, and the condensed matrix is
    $S_p\otimes\widetilde C_{K,j}+\ord{h_K}$. The constants may depend on
    $p$, the dimension and the coefficient bounds, but not on element lengths
    or their ratios. For $p=1$, the bubble block is absent and no elimination
    is required. An element may be frozen at different endpoints when its two
    endpoint rows are considered.

    We assemble the condensed equations at the nodes of $J$. We write $u_j$ for
    the endpoint coefficient at $x_j$ and $\omega_j=\sum_{K\ni x_j}h_K$,
    where the sum contains one element at an endpoint of $J$ and two at an
    interior node. For every element incident on $x_j$, we have
    $\widetilde C_{K,j}=C(x_j)$. We divide the row by $s\omega_j$ and multiply
    it by $C(x_j)^{-1}$. The frozen diagonal block is the identity and the sum
    of the norms of the frozen off-diagonal blocks is at most $|t|/s$.
    The perturbation row sum is $\ord{\sum_{K\ni x_j}h_K^2/\omega_j}=\ord{H}$, and the normalised
    right-hand side is bounded by a constant times $\norm{F}{\infty,J}$.
    Consequently, at a node $x_j$ where $|u_j|$ is largest, we have
    \[
      \bigl(1-\tfrac1{p+1}-cH\bigr)\max_j|u_j|
         \lesssim \norm{F}{\infty,J},
    \]
    with a constant $c$ independent of the mesh and $J$. For sufficiently
    small $H$, the factor on the left is positive. In particular, the
    homogeneous condensed system has only the zero solution. Since the system
    is square, it is invertible. The local bubble blocks are also invertible,
    so the full reaction system has a unique solution for every $F$. The
    same estimate bounds its endpoint coefficients by
    $\norm{F}{\infty,J}$, and bubble back-substitution and reference-element
    norm equivalence give $\norm{Q_JF}{\infty,J}\lesssim\norm{F}{\infty,J}$.
    Finally, if $F\in Y_{\mathcal T}(J)$, uniqueness shows that $Q_JF=F$, so the
    solution operator is a projection. The bounds do not involve neighbouring
    step ratios, the number of elements, or the length of $J$.
  \end{proof}
  We specify the projection interval $J$ in the proof of the following theorem.

  \begin{theorem}[Balanced-norm convergence]\label{thm:balanced-common}
    We assume that $C(x)$ is smooth and coercive, as in Theorem~\ref{thm:variable}.
    We assume that the mesh is symmetric, $\Theta\leq\theta<1$, and
    the following additional condition holds:
    \begin{equation}\label{eq:balanced-reciprocal-steps}
     H^{p+1}\left(\eps\sum_{K\in\mathcal T}h_K^{-1}\right)^{1/2}
                      \lesssim\theta^p.
    \end{equation}
    Then, for sufficiently small $\theta$, $0<\eps\leq 1$ and $G,C\in C^{p+1}$, we have
    \begin{equation}\label{eq:balanced-common}
     \norm{V-V_{\mathcal T}}{\rm bal}\lesssim M\theta^p.
    \end{equation}
  \end{theorem}
  \begin{proof}
    We set $x_*=q\eps\ln(1/\theta)$. All element monitor integrals are at most
    $\theta$. If $x_*\geq 1/4$, the energy estimate and
    $\norm{U}{\rm bal}\leq\eps^{-1/2}\norm{U}\eps$ suffice, since
    $\theta/\sqrt\eps\lesssim\theta\sqrt{\ln(1/\theta)}\lesssim1$.

    Otherwise, let $a$ be the last mesh node at or before $x_*$.
    To verify the cutoff bounds, note that $[a,x_*]$ is
    contained in a single mesh element. Since $b_L(x_*)=\theta$ and
    $b_L(x)=\e^{-x/(q\eps)}$, the monitor bound gives
    \[
       q\bigl(b_L(a)-\theta\bigr)
       =\eps^{-1}\int_a^{x_*}b_L(x)\,\dx\leq\theta.
    \]
    Hence $b_L(a)\leq(1+q^{-1})\theta$. For sufficiently small $\theta$,
    the right-hand side is less than $\e^{-1/q}$, which implies $a>\eps$.
    The upper bound on $a$ follows from its definition. Symmetry gives
    $1-a$ as a mesh node, so $[a,1-a]$ is a union of complete elements.
    We set $J=[a,1-a]$, $F=[0,a]\cup[1-a,1]$ and $E_\eps=E_L+E_R$.
    Direct integration gives
    \begin{equation}\label{eq:balanced-middle-tail}
     \norm{E_\eps}{L^2(J)}+\eps\norm{E_\eps'}{L^2(J)}
                           \lesssim M\sqrt\eps\theta^\sigma.
    \end{equation}
    On $J$ we choose $W=Q_JR_\eps$ and on $[0,a]$ we set
    \[
       W=IV+(x/a)d_L,\qquad d_L=(Q_JR_\eps)(a)-V(a),
    \]
    and use the reflected correction on $[1-a,1]$, with
    $d_R=(Q_JR_\eps)(1-a)-V(1-a)$. Thus we obtain $W\in X_{0,\mathcal T}$ and its endpoint
    values equal those of $V$.

    The projection $Q_J$ fixes $IR_\eps|_J$, so its supremum stability
    and the interpolation error estimates \eqref{eq:mesh-interp-common} give
    \[
     \norm{Q_JR_\eps-IR_\eps}{\infty,J}\lesssim MH^{p+1},\qquad
     |d_L|+|d_R|\lesssim M(H^{p+1}+\theta^\sigma)
                                        \lesssim M\theta^{p+1}.
    \]
    An elementwise inverse estimate and \eqref{eq:balanced-reciprocal-steps}
    therefore imply
    \[
     \sqrt\eps\norm{(Q_JR_\eps-IR_\eps)'}{L^2(J)}
     \lesssim MH^{p+1}\left(\eps\sum_{K\subset J}h_K^{-1}\right)^{1/2}
     \lesssim M\theta^p.
    \]
    On $F$ the corrections have a weighted derivative norm of
    $\ord{\sqrt{\eps/a}(|d_L|+|d_R|)}$. The interpolation error estimates, the layer tail bound
    and $a\gtrsim\eps$ consequently give
    \begin{align*}
     \norm{V-W}{\rm bal}&\lesssim M\theta^p,\\
     \norm{V-W}{L^2(F)} &\lesssim M\sqrt a\theta^{p+1}
                            \lesssim M\sqrt\eps\theta^p.
    \end{align*}
    The last step uses boundedness of $\theta\sqrt{\ln(1/\theta)}$.

    For any $Z\in X_{0,\mathcal T}$, the middle reaction contribution of
    $Q_JR_\eps-R_\eps$ vanishes. The remaining terms give
    \begin{align*}
     |a_\eps(W-V,Z)|
       &\lesssim \left(\eps\norm{(W-V)'}{L^2}
                       +\norm{W-V}{L^2(F)}
                       +\norm{E_\eps}{L^2(J)}\right)\norm{Z}\eps\\
       &\lesssim M\sqrt\eps\theta^p\norm{Z}\eps.
    \end{align*}
    Finally, coercivity 
    together with Galerkin orthogonality,
    yields $\norm{W-V_{\mathcal T}}\eps\lesssim M\sqrt\eps\theta^p$.
    Because $0<\eps\leq1$, the definitions of the norms imply
    $\norm{Z}{\rm bal}\leq\eps^{-1/2}\norm{Z}\eps$. Consequently,
    \[
       \norm{W-V_{\mathcal T}}{\rm bal}
         \leq\eps^{-1/2}\norm{W-V_{\mathcal T}}\eps
         \lesssim M\theta^p.
    \]
    The triangle inequality and the bound for $V-W$ then give the result.
  \end{proof}

  \begin{remark}
    A closer inspection of the above proof shows that only reciprocal
    lengths in $J$ enter the analysis. Thus
    \eqref{eq:balanced-reciprocal-steps} can be weakened to
    \begin{equation}\label{eq:localreciprocal}
       H^{p+1}\left(\eps\sum_{K\subset J}h_K^{-1}\right)^{1/2}
                          \lesssim\theta^p,
    \end{equation}
    whenever the middle projection is needed. Here $J$ is the interval selected
    in the proof, not an arbitrary middle interval. For $\theta<1$
    and $x_*=q\eps\ln(1/\theta)<1/4$, we set
    \[
     j_*=\max\{j:x_j\le x_*\},\qquad a=x_{j_*},\qquad J=[x_{j_*},x_{n-j_*}],
    \]
    where $x_{n-j_*}=1-a$ by symmetry. In the other case, $x_*\geq 1/4$,
    the proof uses the energy estimate directly and no interval $J$ is needed.
    When needed, $J$ is a union of complete elements and its endpoints need
    not coincide with mesh transition points.
  \end{remark}

  \begin{remark}
    A simple global sufficient condition for a family of $\ord{N}$ elements is
    \begin{gather}\label{eq:suffcond}
      H\lesssim N^{-1}\qmbox{and}h_{\min}\gtrsim\eps/N,
    \end{gather}
    together with a chosen
    upper bound $\theta\gtrsim N^{-1}$. Then,
    $\eps\sum h_K^{-1}\lesssim N^2$, so the left-hand side of
    \eqref{eq:balanced-reciprocal-steps} is $\ord{N^{-p}}\lesssim\theta^p$.
    For each mesh below, we can choose an upper resolution bound $\theta\geq\Theta$ of the stated order, with constants independent of $N$ and $\eps$.
    \begin{itemize}
      \item For Shishkin meshes \eqref{eq:suffcond} holds for all
            $0<\eps\leq 1$. Also, the monitor upper bounds give
            \[
             \theta\lesssim\begin{cases}
                       N^{-1}\ln N,&q\eps\ln N<1/4,\\
                       N^{-1}(1+\eps^{-1}),&q\eps\ln N\ge1/4
                    \end{cases}
                    \rarrow
                    \theta\lesssim N^{-1}\ln N.
            \]
      \item The Bakhvalov--Shishkin mesh has a convex generating function
            and the lower bound $h_{min}\gtrsim\eps/N$. Also $\norm{\psi'}\infty$ is bounded and we have for $q\eps\ln N<1/4$ the bound
            $\theta\lesssim N^{-1}$, if $H\lesssim N^{-1}$, by subdivision if necessary. For $q\eps\ln N\geq 1/4$ the same bound as for the Shishkin mesh follows.
      \item For the equidistributed Bakhvalov mesh,
            we have $1\leq w_\eps\leq\eps^{-1}$ and
            $1\leq\int_0^1w_\eps\leq1+2q$ implying
            $\eps/N\leq h_K\leq(1+2q)/N$.
            Thus we obtain $\theta\lesssim N^{-1}$ for every
            $0<\eps\le1$.
      \item For the Dur\'an-type mesh, the initial
            $\ord{\delta^{-1}}$ elements of length comparable to
            $\delta\eps$ contribute $\ord{\delta^{-2}}$ to
            $\eps\sum h_K^{-1}$. On subsequent full elements,
            $h_K=\delta x_j$ and $x_j$ grows by the factor $1+\delta$.
            Their contribution is therefore bounded by
            \[
              \frac{\eps}{\delta}\sum_{\ell\geq0}
                \frac{1}{\eps(1+\delta)^\ell}
              \lesssim\delta^{-2}.
            \]
            The final-step lower bound and reflection preserve this estimate,
            so $\eps\sum_Kh_K^{-1}\lesssim\delta^{-2}$. Since
            $H\lesssim\delta$, condition
            \eqref{eq:balanced-reciprocal-steps} holds with the choice $\theta=K\delta$ for a sufficiently large $K>0$.
    \end{itemize}
  \end{remark}

  For each of these choices we get
  \begin{equation}\label{eq:rates}
   \norm{V-V_{\mathcal T}}\eps\lesssim M(\theta^{p+1}+\sqrt\eps\theta^p),
   \qquad \norm{V-V_{\mathcal T}}{\rm bal}\lesssim M\theta^p.
  \end{equation}

  Table~\ref{tab:mesh-bounds} summarises the resolution bounds used in
  \eqref{eq:rates}. The balanced estimate requires the stated symmetry
  and reciprocal step condition for sufficiently small $\theta$.
  \begin{table}[htbp]
    \centering
    \begin{tabular}{lc}
    Mesh & Upper bound for $\theta$ \\ \hline
    Shishkin                                            & $\ord{N^{-1}\ln N}$\\
    Bakhvalov--Shishkin, $\tau<1/4$, $H\lesssim N^{-1}$ & $\ord{N^{-1}}$\\
    Bakhvalov--Shishkin, $\tau=1/4$                     & $\ord{N^{-1}\ln N}$\\
    Equidistributed Bakhvalov                           & $\ord{N^{-1}}$\\
    Dur\'an-type                                        & $\ord{\delta}$
    \end{tabular}
    \caption{Mesh resolution bounds for the energy and balanced norms.}
    \label{tab:mesh-bounds}
  \end{table}

  Changing variables gives the physical error norms
  \[
   \norm{u-u_{\mathcal T}}{L^2(0,mh)}^2   =h\norm{V-V_{\mathcal T}}{L^2}^2,\qquad
   \norm{(u-u_{\mathcal T})'}{L^2(0,mh)}^2=h^{-1}\norm{(V-V_{\mathcal T})'}{L^2}^2.
  \]
  Thus the physical energy norm with $\eps_{\mathrm{phys}}=h\eps$
  is $\sqrt h$ times the folded energy norm. The physical balanced norm
  with derivative weight $\eps_{\mathrm{phys}}$ is equivalent to the
  folded balanced norm for fixed $h$.

  Note that the constants in the interpolation and Galerkin estimates may
  depend on the fixed degree, dimension, coefficient and coercivity bounds,
  layer decay rate and fixed mesh parameters. Under the spectral hypotheses,
  decomposition constants can also depend on coefficient inverse bounds and
  on the inverse limiting matching matrix. They are independent of $\eps$
  and the mesh resolution within the stated ranges.

\section{Numerical experiments}\label{sec:numerics}
\subsection{Test problems and layer structure}
  We consider two problems with unit cells, so that the physical and
  folded perturbation parameters agree.
  For the first problem, on $s\in(0,2)$, we set
  \[
    -\eps^2u''(s)+(3+0.2s)u(s)-0.5u(s-1)+0.3u(s+1)
      =1+\sin(\pi s/2),
  \]
  with exterior data $\eta(s)=0.2+0.1s$ and corresponding boundary values
  $u(0)=0.2$ and $u(2)=0.4$. The folded reaction matrix is
  \[
    C_1(x)=\begin{pmatrix}3+0.2x&0.3\\-0.5&3.2+0.2x\end{pmatrix}.
  \]

  For the second problem, on $s\in(0,4)$, we prescribe
  \[
   \begin{split}
     -\eps^2u''(s)
       &+(3+0.2s)u(s)-0.5u(s-1)+(0.5+s)u(s+1)\\
       &+(-1+2s)u(s-2)-5u(s+2)+3u(s+3)
       =1+\sin(\pi s/2),
   \end{split}
  \]
  with exterior data $\eta(s)=s$ and endpoint values $u(0)=0$, $u(4)=4$.
  Its folded reaction matrix is
  \[
   C_2(x)=\begin{pmatrix}
           3+0.2x&0.5+x&-5&3\\
           -0.5&3.2+0.2x&1.5+x&-5\\
           3+2x&-0.5&3.4+0.2x&2.5+x\\
           0&5+2x&-0.5&3.6+0.2x
          \end{pmatrix}.
  \]
  We write $C_{i,s}=(C_i+C_i^\top)/2$ for $i=1,2$.
  We verify \eqref{eq:coercive} with $\gamma_1=2.9$ and $\gamma_2=0.9$.
  Since the symmetric parts $C_{i,s}$ are affine in $x$, it suffices to
  check positive definiteness of $C_{i,s}(x)-\gamma_i I$ at the endpoints.
  The leading principal minors are
  \[
  \begin{array}{cc|cccc}
    i&x&1&2&3&4\\ \hline
    1&0&1/10&1/50& &\\
    1&1&3/10&7/50& &\\
    2&0&21/10&483/100&37/4&87/100\\
    2&1&23/10&11/2&251/20&5429/400
  \end{array}
  \]
  and hence both problems satisfy the coercivity assumption.

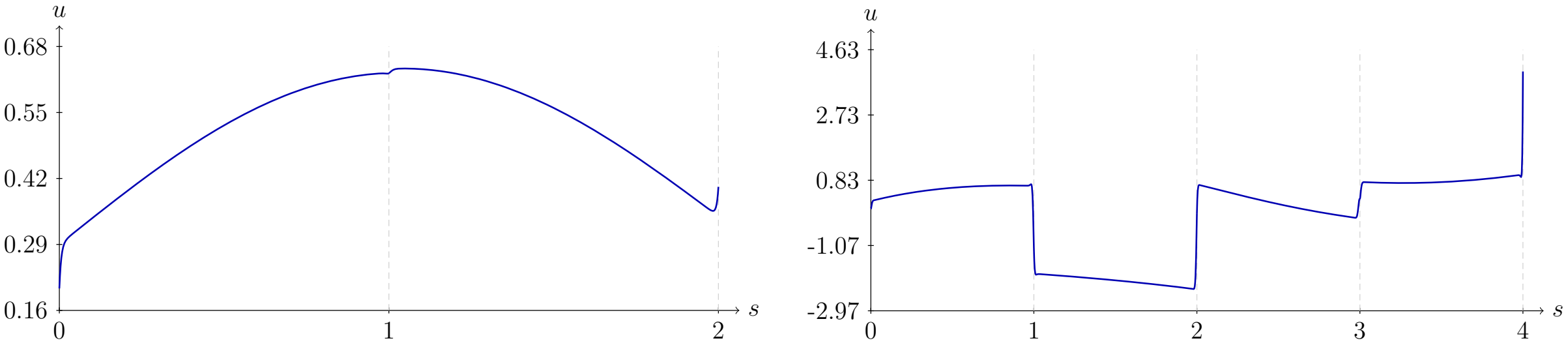
\begin{figure}[htbp]
    \centering
    \begin{minipage}[t]{0.49\textwidth}
    \centering
    \resizebox{\linewidth}{!}{%
    \begin{tikzpicture}[x=1cm,y=1cm]
      \draw[->] (0,0) -- (11.35,0) node[right] {$s$};
      \draw[->] (0,0) -- (0,4.75) node[above] {$u$};
      \draw (0.0000,0.05) -- (0.0000,-0.05) node[below] {0};
      \draw (5.5000,0.05) -- (5.5000,-0.05) node[below] {1};
      \draw[gray!35,densely dashed] (5.5000,0) -- (5.5000,4.4);
      \draw (11.0000,0.05) -- (11.0000,-0.05) node[below] {2};
      \draw[gray!35,densely dashed] (11.000,0) -- (11.000,4.4);
      \draw (0.05,0.0000) -- (-0.05,0.0000) node[left] {0.16};
      \draw (0.05,1.1000) -- (-0.05,1.1000) node[left] {0.29};
      \draw (0.05,2.2000) -- (-0.05,2.2000) node[left] {0.42};
      \draw (0.05,3.3000) -- (-0.05,3.3000) node[left] {0.55};
      \draw (0.05,4.4000) -- (-0.05,4.4000) node[left] {0.68};
      \draw[blue!70!black,thick] plot coordinates {(0.0000,0.3667) (0.0103,0.5795) (0.0210,0.7407) (0.0333,0.8735) (0.0476,0.9781) (0.0641,1.0573) (0.0832,1.1161) (0.1069,1.1627) (0.1385,1.2032) (0.1741,1.2376) (0.2301,1.2846) (0.6150,1.5900) (0.9694,1.8659) (1.2978,2.1150) (1.5164,2.2762) (1.7407,2.4370) (1.9650,2.5925) (2.1893,2.7420) (2.4136,2.8851) (2.6379,3.0212) (2.8621,3.1496) (3.0864,3.2700) (3.3107,3.3819) (3.5350,3.4849) (3.7593,3.5786) (3.8714,3.6218) (4.0957,3.7009) (4.3087,3.7666) (4.5306,3.8253) (4.7163,3.8664) (4.9332,3.9053) (5.1441,3.9335) (5.3322,3.9500) (5.4012,3.9519) (5.4754,3.9477) (5.4886,3.9491) (5.5000,3.9535)};
      \draw[blue!70!black,thick] plot coordinates {(5.5000,3.9535) (5.5463,3.9938) (5.5742,4.0115) (5.6103,4.0240) (5.6597,4.0309) (5.7690,4.0333) (5.9254,4.0293) (6.0759,4.0204) (6.2304,4.0062) (6.3751,3.9883) (6.5139,3.9669) (6.6249,3.9469) (6.7978,3.9106) (7.0164,3.8559) (7.1286,3.8241) (7.3529,3.7531) (7.4650,3.7140) (7.6893,3.6287) (7.9136,3.5342) (8.1379,3.4310) (8.2500,3.3762) (8.4743,3.2607) (8.6986,3.1376) (8.9229,3.0074) (9.2593,2.8000) (9.4836,2.6545) (9.7022,2.5077) (10.1249,2.2122) (10.4241,1.9955) (10.8063,1.7134) (10.8502,1.6829) (10.8795,1.6663) (10.9060,1.6587) (10.9168,1.6597) (10.9272,1.6645) (10.9359,1.6724) (10.9442,1.6847) (10.9576,1.7177) (10.9704,1.7720) (10.9814,1.8456) (10.9909,1.9372) (11.0000,2.0606)};
    \end{tikzpicture}}
    \end{minipage}%
    \hfill
    \begin{minipage}[t]{0.49\textwidth}
    \centering
    \resizebox{\linewidth}{!}{%
    \begin{tikzpicture}[x=1cm,y=1cm]
      \draw[->] (0,0) -- (11.35,0) node[right] {$s$};
      \draw[->] (0,0) -- (0,4.75) node[above] {$u$};
      \draw (0.0000,0.05) -- (0.0000,-0.05) node[below] {0};
      \draw (2.7500,0.05) -- (2.7500,-0.05) node[below] {1};
      \draw[gray!35,densely dashed] (2.7500,0) -- (2.7500,4.4);
      \draw (5.5000,0.05) -- (5.5000,-0.05) node[below] {2};
      \draw[gray!35,densely dashed] (5.5000,0) -- (5.5000,4.4);
      \draw (8.2500,0.05) -- (8.2500,-0.05) node[below] {3};
      \draw[gray!35,densely dashed] (8.2500,0) -- (8.2500,4.4);
      \draw (11.0000,0.05) -- (11.0000,-0.05) node[below] {4};
      \draw[gray!35,densely dashed] (11.000,0) -- (11.000,4.4);
      \draw (0.05,0.0000) -- (-0.05,0.0000) node[left] {-2.97};
      \draw (0.05,1.1000) -- (-0.05,1.1000) node[left] {-1.07};
      \draw (0.05,2.2000) -- (-0.05,2.2000) node[left] {0.83};
      \draw (0.05,3.3000) -- (-0.05,3.3000) node[left] {2.73};
      \draw (0.05,4.4000) -- (-0.05,4.4000) node[left] {4.63};
      \draw[blue!70!black,thick] plot coordinates {(0.0000,1.7194) (0.0023,1.7205) (0.0046,1.7281) (0.0173,1.8010) (0.0252,1.8329) (0.0342,1.8521) (0.0462,1.8613) (0.2325,1.9044) (0.4015,1.9396) (0.5624,1.9696) (0.7582,2.0016) (0.9264,2.0253) (1.1507,2.0519) (1.3189,2.0683) (1.5432,2.0858) (1.7675,2.0984) (2.0479,2.1080) (2.3372,2.1113) (2.6485,2.1084) (2.6722,2.1128) (2.6965,2.1305) (2.7030,2.1323) (2.7069,2.1293) (2.7107,2.1210) (2.7172,2.0864) (2.7282,1.9262) (2.7371,1.6487) (2.7500,1.0607)};
      \draw[blue!70!black,thick] plot coordinates {(2.7500,1.0607) (2.7569,0.8348) (2.7642,0.7032) (2.7732,0.6318) (2.7786,0.6155) (2.7856,0.6088) (2.8202,0.6184) (2.8563,0.6179) (3.3989,0.5768) (3.9568,0.5289) (4.3493,0.4916) (4.7418,0.4508) (5.1759,0.4015) (5.4457,0.3670) (5.4522,0.3715) (5.4569,0.3805) (5.4644,0.4150) (5.4707,0.4797) (5.4768,0.5916) (5.4865,0.9142) (5.5000,1.6332)};
      \draw[blue!70!black,thick] plot coordinates {(5.5000,1.6332) (5.5069,1.8854) (5.5148,2.0300) (5.5245,2.0992) (5.5314,2.1152) (5.5401,2.1203) (6.3704,1.9136) (6.7068,1.8354) (6.9871,1.7743) (7.2675,1.7177) (7.5479,1.6658) (7.8259,1.6193) (8.1702,1.5672) (8.1817,1.5683) (8.1897,1.5742) (8.1965,1.5859) (8.2030,1.6060) (8.2144,1.6710) (8.2358,1.8580) (8.2413,1.8792) (8.2437,1.8812) (8.2483,1.8797) (8.2500,1.8818)};
      \draw[blue!70!black,thick] plot coordinates {(8.2500,1.8818) (8.2551,1.9129) (8.2705,2.0587) (8.2800,2.1172) (8.2864,2.1409) (8.2931,2.1556) (8.3010,2.1643) (8.3120,2.1684) (8.6076,2.1581) (8.8989,2.1536) (9.1764,2.1548) (9.4568,2.1615) (9.7932,2.1770) (10.1857,2.2051) (10.5321,2.2388) (10.9231,2.2854) (10.9353,2.2849) (10.9440,2.2816) (10.9644,2.2574) (10.9693,2.2564) (10.9755,2.2789) (10.9808,2.3464) (10.9883,2.6173) (10.9949,3.1900) (11.0000,4.0333)};
    \end{tikzpicture}}
    \end{minipage}
    \caption{Unfolded numerical solutions for the first example (left) and
    second example (right), with $\eps=10^{-2}$, $N=256$ and $p=4$ on the
    Bakhvalov mesh. Dashed lines indicate cell interfaces.}
    \label{fig:num-examples}
  \end{figure}

  Each component can have a layer at either endpoint of the reference
  interval. On joining the components, the right layer of cell $i$ and
  the left layer of cell $i+1$ meet at $s=ih$. Thus the mesh resolves
  both sides of each interior interface.
  The two representative solutions are shown in Figure~\ref{fig:num-examples}.
  The plots use a rather large $\eps=10^{-2}$ to make the narrow layers visible on the physical scale.

\subsection{Convergence and dependence on diffusion}
  We use continuous piecewise polynomials of degrees $p\in\{1,2,3\}$
  on Bakhvalov--Shishkin and equidistributed Bakhvalov meshes with
  $N$ elements per cell and no additional subdivision. We take
  $\kappa=0.9$, $\sigma=4.5$ and hence $q=5$. The decay rate is
  admissible since $0.9<\sqrt{\gamma_i}$ for both problems.
  We solve the Galerkin systems directly. We use five Gauss points per
  element for $p=1,2$ and six for $p=3$. This integrates the bilinear
  form exactly and approximates the non-polynomial forcing.

  For the mesh corresponding to $N$ we write $V_N=V_{\mathcal T}$.
  We measure the differences from a numerical reference solution by
  \[
    E_N=\norm{V_N-V_{\rm ref}}\eps,\qquad
    E_{N,\rm bal}=\norm{V_N-V_{\rm ref}}{\rm bal}.
  \]
  For the parameter study we compute the reference solution on a
  Bakhvalov mesh with $N=768$, $p=5$. For the refinement study at
  $\eps=10^{-6}$ we use $N=3072$, $p=6$ on a Bakhvalov mesh.
  We compare the latter with an independent reference solution on a
  Bakhvalov--Shishkin mesh with
  $N=4096$, $p=5$. It gives differences of $1.19\cdot10^{-13}$ in $E_N$
  and $1.03\cdot10^{-10}$ in $E_{N,\rm bal}$ for the first example, and
  $3.23\cdot10^{-13}$ in $E_N$ and $2.87\cdot10^{-10}$ in $E_{N,\rm bal}$ for the
  second, which are much smaller than the values in the corresponding tables.
  These differences provide a numerical check on reference sensitivity.

  We first examine the robustness of the numerical method. We fix $N=128$ and $p=2$,
  and vary $\eps$.
  Tables~\ref{tab:num-parameter-3} and \ref{tab:num-parameter-4} show the results
  in the balanced- and energy-norm approximations.
  \begin{table}[htbp]
    \centering
    \begin{minipage}{\textwidth}
    \centering\small
    \setlength{\tabcolsep}{3pt}\begin{tabular}{c|cc|cc}
      & \multicolumn{2}{c|}{Bakhvalov--Shishkin mesh} & \multicolumn{2}{c}{Bakhvalov}\\
      $\eps$ & $E_N$ & $E_{N,\rm bal}$ & $E_N$ & $E_{N,\rm bal}$\\
      \hline
      $10^{-4}$ & $3.165\mathord{\cdot}10^{-6}$ & $3.164\mathord{\cdot}10^{-4}$ & $4.094\mathord{\cdot}10^{-6}$ & $9.747\mathord{\cdot}10^{-5}$\\
      $10^{-5}$ & $1.001\mathord{\cdot}10^{-6}$ & $3.164\mathord{\cdot}10^{-4}$ & $4.015\mathord{\cdot}10^{-6}$ & $9.759\mathord{\cdot}10^{-5}$\\
      $10^{-6}$ & $3.175\mathord{\cdot}10^{-7}$ & $3.164\mathord{\cdot}10^{-4}$ & $4.008\mathord{\cdot}10^{-6}$ & $9.761\mathord{\cdot}10^{-5}$\\
      $10^{-7}$ & $1.034\mathord{\cdot}10^{-7}$ & $3.164\mathord{\cdot}10^{-4}$ & $4.007\mathord{\cdot}10^{-6}$ & $9.761\mathord{\cdot}10^{-5}$\\
      $10^{-8}$ & $4.092\mathord{\cdot}10^{-8}$ & $3.164\mathord{\cdot}10^{-4}$ & $4.007\mathord{\cdot}10^{-6}$ & $9.761\mathord{\cdot}10^{-5}$\\
    \end{tabular}
    \caption{Problem~1, parameter study with $N=128$ and $p=2$.}
    \label{tab:num-parameter-3}
    \end{minipage}
    \medskip
    \begin{minipage}{\textwidth}
    \centering\small
    \setlength{\tabcolsep}{3pt}\begin{tabular}{c|cc|cc}
      & \multicolumn{2}{c|}{Bakhvalov--Shishkin mesh} & \multicolumn{2}{c}{Bakhvalov}\\
      $\eps$ & $E_N$ & $E_{N,\rm bal}$ & $E_N$ & $E_{N,\rm bal}$\\
      \hline
      $10^{-4}$ & $3.506\mathord{\cdot}10^{-4}$ & $3.505\mathord{\cdot}10^{-2}$ & $1.081\mathord{\cdot}10^{-4}$ & $1.080\mathord{\cdot}10^{-2}$\\
      $10^{-5}$ & $1.109\mathord{\cdot}10^{-4}$ & $3.505\mathord{\cdot}10^{-2}$ & $3.464\mathord{\cdot}10^{-5}$ & $1.082\mathord{\cdot}10^{-2}$\\
      $10^{-6}$ & $3.506\mathord{\cdot}10^{-5}$ & $3.505\mathord{\cdot}10^{-2}$ & $1.210\mathord{\cdot}10^{-5}$ & $1.082\mathord{\cdot}10^{-2}$\\
      $10^{-7}$ & $1.109\mathord{\cdot}10^{-5}$ & $3.505\mathord{\cdot}10^{-2}$ & $6.403\mathord{\cdot}10^{-6}$ & $1.082\mathord{\cdot}10^{-2}$\\
      $10^{-8}$ & $3.506\mathord{\cdot}10^{-6}$ & $3.505\mathord{\cdot}10^{-2}$ & $5.520\mathord{\cdot}10^{-6}$ & $1.082\mathord{\cdot}10^{-2}$\\
    \end{tabular}
    \caption{Problem~2, parameter study with $N=128$ and $p=2$.}
    \label{tab:num-parameter-4}
    \end{minipage}
  \end{table}
  The balanced-norm differences vary little over the tested range of $\eps$. The energy-norm results also remain bounded, though
  several decrease with $\eps$. This finite set of experiments illustrates the
  parameter-uniform behaviour and the reason for looking into the balanced norm.

  Next, we examine the convergence behaviour. We fix the perturbation parameter
  $\eps=10^{-6}$ and use $N=2^k$, $k\in\{5,\ldots,10\}$, to construct the meshes for each
  polynomial degree. For either difference $D_N$ we report the observed order
  $\log_2(D_{N/2}/D_N)$.
  Tables~\ref{tab:num-refinement-3-0} to \ref{tab:num-refinement-4-1}%
  \begin{table}[tbp]
    \centering
    \footnotesize
    \setlength{\tabcolsep}{3pt}\begin{tabular}{cr|rr|rr|rr}
      & & \multicolumn{2}{c|}{$p=1$} & \multicolumn{2}{c|}{$p=2$} & \multicolumn{2}{c}{$p=3$}\\
      norm & $N$ & difference & order & difference & order & difference & order\\
      \hline\rule{0pt}{10pt}%
     $E_N$ &   32 & $1.193\mathord{\cdot}10^{-4}$ &  --  & $4.944\mathord{\cdot}10^{-6}$ &  --  & $4.639\mathord{\cdot}10^{-7}$ &  -- \\
         &   64 & $3.308\mathord{\cdot}10^{-5}$ & 1.85 & $1.255\mathord{\cdot}10^{-6}$ & 1.98 & $6.215\mathord{\cdot}10^{-8}$ & 2.90\\
         &  128 & $1.098\mathord{\cdot}10^{-5}$ & 1.59 & $3.175\mathord{\cdot}10^{-7}$ & 1.98 & $8.000\mathord{\cdot}10^{-9}$ & 2.96\\
         &  256 & $4.546\mathord{\cdot}10^{-6}$ & 1.27 & $7.994\mathord{\cdot}10^{-8}$ & 1.99 & $1.013\mathord{\cdot}10^{-9}$ & 2.98\\
         &  512 & $2.141\mathord{\cdot}10^{-6}$ & 1.09 & $2.006\mathord{\cdot}10^{-8}$ & 1.99 & $1.275\mathord{\cdot}10^{-10}$ & 2.99\\
         & 1024 & $1.054\mathord{\cdot}10^{-6}$ & 1.02 & $5.025\mathord{\cdot}10^{-9}$ & 2.00 & $1.598\mathord{\cdot}10^{-11}$ & 3.00\\
      \hline\rule{0pt}{10pt}%
     $E_{N,\rm bal}$ &   32 & $3.138\mathord{\cdot}10^{-2}$ &  --  & $4.649\mathord{\cdot}10^{-3}$ &  --  & $4.628\mathord{\cdot}10^{-4}$ &  -- \\
         &   64 & $1.637\mathord{\cdot}10^{-2}$ & 0.94 & $1.236\mathord{\cdot}10^{-3}$ & 1.91 & $6.211\mathord{\cdot}10^{-5}$ & 2.90\\
         &  128 & $8.306\mathord{\cdot}10^{-3}$ & 0.98 & $3.164\mathord{\cdot}10^{-4}$ & 1.97 & $7.999\mathord{\cdot}10^{-6}$ & 2.96\\
         &  256 & $4.176\mathord{\cdot}10^{-3}$ & 0.99 & $7.987\mathord{\cdot}10^{-5}$ & 1.99 & $1.013\mathord{\cdot}10^{-6}$ & 2.98\\
         &  512 & $2.093\mathord{\cdot}10^{-3}$ & 1.00 & $2.006\mathord{\cdot}10^{-5}$ & 1.99 & $1.275\mathord{\cdot}10^{-7}$ & 2.99\\
         & 1024 & $1.048\mathord{\cdot}10^{-3}$ & 1.00 & $5.024\mathord{\cdot}10^{-6}$ & 2.00 & $1.598\mathord{\cdot}10^{-8}$ & 3.00\\
    \end{tabular}
    \caption{Problem~1, refinement with $\eps=10^{-6}$ on the Bakhvalov--Shishkin mesh.}
    \label{tab:num-refinement-3-0}
  \end{table}
  \begin{table}[tbp]
  \centering
  \footnotesize
  \setlength{\tabcolsep}{3pt}\begin{tabular}{cr|rr|rr|rr}
  & & \multicolumn{2}{c|}{$p=1$} & \multicolumn{2}{c|}{$p=2$} & \multicolumn{2}{c}{$p=3$}\\
  norm & $N$ & difference & order & difference & order & difference & order\\
      \hline\rule{0pt}{10pt}%
     $E_N$ &   32 & $3.348\mathord{\cdot}10^{-3}$ &  --  & $1.862\mathord{\cdot}10^{-4}$ &  --  & $4.963\mathord{\cdot}10^{-6}$ &  -- \\
         &   64 & $8.351\mathord{\cdot}10^{-4}$ & 2.00 & $2.980\mathord{\cdot}10^{-5}$ & 2.64 & $3.152\mathord{\cdot}10^{-7}$ & 3.98\\
         &  128 & $2.106\mathord{\cdot}10^{-4}$ & 1.99 & $4.008\mathord{\cdot}10^{-6}$ & 2.89 & $2.031\mathord{\cdot}10^{-8}$ & 3.96\\
         &  256 & $5.357\mathord{\cdot}10^{-5}$ & 1.97 & $5.228\mathord{\cdot}10^{-7}$ & 2.94 & $1.316\mathord{\cdot}10^{-9}$ & 3.95\\
         &  512 & $1.361\mathord{\cdot}10^{-5}$ & 1.98 & $6.724\mathord{\cdot}10^{-8}$ & 2.96 & $8.555\mathord{\cdot}10^{-11}$ & 3.94\\
         & 1024 & $3.432\mathord{\cdot}10^{-6}$ & 1.99 & $8.557\mathord{\cdot}10^{-9}$ & 2.97 & $5.822\mathord{\cdot}10^{-12}$ & 3.88\\
      \hline\rule{0pt}{10pt}%
     $E_{N,\rm bal}$ &   32 & $1.857\mathord{\cdot}10^{-2}$ &  --  & $1.561\mathord{\cdot}10^{-3}$ &  --  & $8.668\mathord{\cdot}10^{-5}$ &  -- \\
         &   64 & $9.296\mathord{\cdot}10^{-3}$ & 1.00 & $3.925\mathord{\cdot}10^{-4}$ & 1.99 & $1.092\mathord{\cdot}10^{-5}$ & 2.99\\
         &  128 & $4.621\mathord{\cdot}10^{-3}$ & 1.01 & $9.761\mathord{\cdot}10^{-5}$ & 2.01 & $1.365\mathord{\cdot}10^{-6}$ & 3.00\\
         &  256 & $2.308\mathord{\cdot}10^{-3}$ & 1.00 & $2.437\mathord{\cdot}10^{-5}$ & 2.00 & $1.706\mathord{\cdot}10^{-7}$ & 3.00\\
         &  512 & $1.154\mathord{\cdot}10^{-3}$ & 1.00 & $6.092\mathord{\cdot}10^{-6}$ & 2.00 & $2.133\mathord{\cdot}10^{-8}$ & 3.00\\
         & 1024 & $5.768\mathord{\cdot}10^{-4}$ & 1.00 & $1.523\mathord{\cdot}10^{-6}$ & 2.00 & $2.668\mathord{\cdot}10^{-9}$ & 3.00\\
  \end{tabular}
  \caption{Problem~1, refinement with $\eps=10^{-6}$ on the Bakhvalov mesh.}
  \label{tab:num-refinement-3-1}
  \end{table}
  \begin{table}[tbp]
  \centering
  \footnotesize
  \setlength{\tabcolsep}{3pt}\begin{tabular}{cr|rr|rr|rr}
  & & \multicolumn{2}{c|}{$p=1$} & \multicolumn{2}{c|}{$p=2$} & \multicolumn{2}{c}{$p=3$}\\
  norm & $N$ & difference & order & difference & order & difference & order\\
      \hline\rule{0pt}{10pt}%
     $E_N$ &   32 & $2.329\mathord{\cdot}10^{-3}$ &  --  & $4.911\mathord{\cdot}10^{-4}$ &  --  & $7.537\mathord{\cdot}10^{-5}$ &  -- \\
         &   64 & $1.216\mathord{\cdot}10^{-3}$ & 0.94 & $1.356\mathord{\cdot}10^{-4}$ & 1.86 & $1.048\mathord{\cdot}10^{-5}$ & 2.85\\
         &  128 & $6.174\mathord{\cdot}10^{-4}$ & 0.98 & $3.506\mathord{\cdot}10^{-5}$ & 1.95 & $1.362\mathord{\cdot}10^{-6}$ & 2.94\\
         &  256 & $3.105\mathord{\cdot}10^{-4}$ & 0.99 & $8.876\mathord{\cdot}10^{-6}$ & 1.98 & $1.730\mathord{\cdot}10^{-7}$ & 2.98\\
         &  512 & $1.556\mathord{\cdot}10^{-4}$ & 1.00 & $2.230\mathord{\cdot}10^{-6}$ & 1.99 & $2.177\mathord{\cdot}10^{-8}$ & 2.99\\
         & 1024 & $7.789\mathord{\cdot}10^{-5}$ & 1.00 & $5.589\mathord{\cdot}10^{-7}$ & 2.00 & $2.730\mathord{\cdot}10^{-9}$ & 3.00\\
      \hline\rule{0pt}{10pt}%
     $E_{N,\rm bal}$ &   32 & $2.279\mathord{\cdot}10^{0}$  &  --  & $4.888\mathord{\cdot}10^{-1}$ &  --  & $7.519\mathord{\cdot}10^{-2}$ &  -- \\
         &   64 & $1.210\mathord{\cdot}10^{0}$  & 0.91 & $1.354\mathord{\cdot}10^{-1}$ & 1.85 & $1.048\mathord{\cdot}10^{-2}$ & 2.84\\
         &  128 & $6.166\mathord{\cdot}10^{-1}$ & 0.97 & $3.505\mathord{\cdot}10^{-2}$ & 1.95 & $1.362\mathord{\cdot}10^{-3}$ & 2.94\\
         &  256 & $3.104\mathord{\cdot}10^{-1}$ & 0.99 & $8.875\mathord{\cdot}10^{-3}$ & 1.98 & $1.730\mathord{\cdot}10^{-4}$ & 2.98\\
         &  512 & $1.556\mathord{\cdot}10^{-1}$ & 1.00 & $2.230\mathord{\cdot}10^{-3}$ & 1.99 & $2.177\mathord{\cdot}10^{-5}$ & 2.99\\
         & 1024 & $7.789\mathord{\cdot}10^{-2}$ & 1.00 & $5.589\mathord{\cdot}10^{-4}$ & 2.00 & $2.730\mathord{\cdot}10^{-6}$ & 3.00\\
  \end{tabular}
  \caption{Problem~2, refinement with $\eps=10^{-6}$ on the Bakhvalov--Shishkin mesh.}
  \label{tab:num-refinement-4-0}
  \end{table}
  \begin{table}[tbp]
  \centering
  \footnotesize
  \setlength{\tabcolsep}{3pt}\begin{tabular}{cr|rr|rr|rr}
  & & \multicolumn{2}{c|}{$p=1$} & \multicolumn{2}{c|}{$p=2$} & \multicolumn{2}{c}{$p=3$}\\
  norm & $N$ & difference & order & difference & order & difference & order\\
      \hline\rule{0pt}{10pt}%
    $E_N$ &   32 & $7.487\mathord{\cdot}10^{-3}$ &  --  & $2.920\mathord{\cdot}10^{-4}$ &  --  & $1.583\mathord{\cdot}10^{-5}$ &  -- \\
        &   64 & $2.008\mathord{\cdot}10^{-3}$ & 1.90 & $5.866\mathord{\cdot}10^{-5}$ & 2.32 & $1.900\mathord{\cdot}10^{-6}$ & 3.06\\
        &  128 & $5.884\mathord{\cdot}10^{-4}$ & 1.77 & $1.210\mathord{\cdot}10^{-5}$ & 2.28 & $2.344\mathord{\cdot}10^{-7}$ & 3.02\\
        &  256 & $2.105\mathord{\cdot}10^{-4}$ & 1.48 & $2.802\mathord{\cdot}10^{-6}$ & 2.11 & $2.920\mathord{\cdot}10^{-8}$ & 3.01\\
        &  512 & $9.119\mathord{\cdot}10^{-5}$ & 1.21 & $6.838\mathord{\cdot}10^{-7}$ & 2.03 & $3.646\mathord{\cdot}10^{-9}$ & 3.00\\
        & 1024 & $4.357\mathord{\cdot}10^{-5}$ & 1.07 & $1.698\mathord{\cdot}10^{-7}$ & 2.01 & $4.556\mathord{\cdot}10^{-10}$ & 3.00\\
      \hline\rule{0pt}{10pt}%
    $E_{N,\rm bal}$ &   32 & $1.347\mathord{\cdot}10^{0}$  &  --  & $1.680\mathord{\cdot}10^{-1}$ &  --  & $1.454\mathord{\cdot}10^{-2}$ &  -- \\
        &   64 & $6.830\mathord{\cdot}10^{-1}$ & 0.98 & $4.302\mathord{\cdot}10^{-2}$ & 1.97 & $1.854\mathord{\cdot}10^{-3}$ & 2.97\\
        &  128 & $3.427\mathord{\cdot}10^{-1}$ & 0.99 & $1.082\mathord{\cdot}10^{-2}$ & 1.99 & $2.329\mathord{\cdot}10^{-4}$ & 2.99\\
        &  256 & $1.715\mathord{\cdot}10^{-1}$ & 1.00 & $2.709\mathord{\cdot}10^{-3}$ & 2.00 & $2.914\mathord{\cdot}10^{-5}$ & 3.00\\
        &  512 & $8.576\mathord{\cdot}10^{-2}$ & 1.00 & $6.775\mathord{\cdot}10^{-4}$ & 2.00 & $3.644\mathord{\cdot}10^{-6}$ & 3.00\\
        & 1024 & $4.288\mathord{\cdot}10^{-2}$ & 1.00 & $1.694\mathord{\cdot}10^{-4}$ & 2.00 & $4.555\mathord{\cdot}10^{-7}$ & 3.00\\
  \end{tabular}
  \caption{Problem~2, refinement with $\eps=10^{-6}$ on the Bakhvalov mesh.}
  \label{tab:num-refinement-4-1}
  \end{table}
  show the results of the convergence study for the two examples on the two meshes.
  We observe convergence rates of almost order $p$ in the balanced norm.
  For the energy norm, we observe in the first example on the Bakhvalov mesh
  an increased order of almost $p+1$, probably because the
  $L^2$ component dominates, while for the second example and on the Bakhvalov--Shishkin mesh
  the order is almost $p$.
\paragraph{Use of AI.}

  The author used ChatGPT (GPT-6.1 Terra, OpenAI) as an aid in exploring mathematical arguments,
  reviewing references, and revising the exposition and \LaTeX{} source of this paper.
  The author reviewed the resulting material and takes responsibility for the mathematical
  claims, references, and final text.

  \bibliographystyle{plainurl}
  \bibliography{lit}
\end{document}